\documentclass[12pt,english]{article}
\usepackage[T1]{fontenc}
\usepackage[a4paper]{geometry}
\usepackage{babel}
\usepackage{mathrsfs}
\usepackage{mathtools}
\usepackage{amsthm}
\usepackage{amssymb}
\usepackage{wasysym}
\usepackage[bookmarks=false,
 breaklinks=false,pdfborder={0 0 1},backref=section,colorlinks=false]
 {hyperref}

\usepackage{currfile}

\makeatletter
\theoremstyle{plain}
\newtheorem{thm}{\protect\theoremname}
\theoremstyle{plain}
\newtheorem{lem}[thm]{\protect\lemmaname}
\theoremstyle{plain}
\newtheorem{cor}[thm]{\protect\corollaryname}
\theoremstyle{remark}
\newtheorem{rem}[thm]{\protect\remarkname}
\theoremstyle{plain}
\newtheorem{prop}[thm]{\protect\propositionname}

\numberwithin{equation}{section}

\newenvironment{uprightsubpoints}{\par\upshape}{\par}

\newcommand{\ld}{\mathbin{\mathpalette\ld@{}}}
\newcommand{\ld@}[2]{%
  \ooalign{$\m@th#1\circ$\cr\hidewidth$\m@th#1\cdot$\hidewidth\cr}%
}

\makeatother

\providecommand{\corollaryname}{Corollary}
\providecommand{\lemmaname}{Lemma}
\providecommand{\propositionname}{Proposition}
\providecommand{\remarkname}{Remark}
\providecommand{\theoremname}{Theorem}

\begin{document}
\title{Traces of convex subdifferentials}
\author{M.D. Voisei}
\date{}
\maketitle
\begin{abstract}
Two Fenchel subgradients of the same marginal at the same
attained fiber can behave differently under convexification
of the underlying graph. When the convexified graph satisfies
a qualification ensuring exact duality with attainment, we give
an exact test: a subgradient is represented through the original
relation if and only if convexification leaves the marginal conjugate
unchanged at that slope. In arbitrary dual systems we
distinguish this graph-support representation from the
zero-level polar trace and separate finite primal attainment,
equality of dual values, and finite dual attainment. For sums,
we also give a two-dimensional example in which the
subdifferential sum rule holds globally despite a finite
conjugate gap at slopes with no attained primal tilt.
\end{abstract}

\strut


\section{Introduction}

Given a relation $N:X\rightrightarrows U$ and a function $g$ on $U$,
we study the marginal $x\mapsto\inf_{u\in N(x)}g(u)$ in a specified
duality. By the \emph{trace} we mean the set of pairs $(x,y)$ in its
subdifferential graph for which the slope $y$ is represented by a
cost subgradient at an attained fiber minimum, through the polar of
the relation and its contact equality. The graph formula separates
three tests: finite primal attainment, equality of the primal and
dual conjugate values at the given slope, and finite dual attainment.
It identifies the represented part even when the full chain rule
fails. We also study the chain rule obtained by retaining the
actual graph support value, which need not be zero.

The main point is that two subgradients of the same marginal
at the same attained fiber can behave differently under
convexification. Write $\phi=g\ld N$ and let $\phi_Q=g\ld Q$,
where $Q$ has graph $\operatorname{conv}\operatorname{Graph}N$.
Fix $x$ where the original fiber minimum is attained and finite,
and take $y\in\partial\phi(x)$. Under the stated qualification
on $Q$, Theorem~\ref{thm:nonconvex-transfer} gives the exact test:
the graph-support representation through $N$ exists precisely
when $\phi_Q^*(y)=\phi^*(y)$.
Remark~\ref{ex:nonconvex-partial-slopes} exhibits a single
fiber with original subgradient interval $[-1,1]$ and
represented interval $[0,1]$.

\paragraph{Relation to previous work.}
The marginal-function setting itself is classical. Cuong,
Mordukhovich, Nam and Cartmell \cite[Theorem~8.1]{CuongEtAl22a}
give a coderivative formula for convex-graph multifunctions in
general vector spaces under algebraic-core qualifications. Related
polyhedral calculus in locally convex spaces is developed in
\cite{CuongEtAl22b}. Our graph formula instead uses a given bilinear
pairing and a global polar, and is valid for arbitrary relations,
including nonconvex graphs. It is a description of a trace; it does
not assert the full coderivative formula without a qualification.
Nam, Sandine, Thieu and Yen \cite[Theorem~3.4]{NamEtAl24}
characterize the convex coderivative by attained graph support.
Their conjugate sum rule \cite[Theorem~6.2]{NamEtAl24}, applied to
$(x,u)\mapsto g(u)$ and $\iota_{\operatorname{Graph}N}$ at $(y,0)$,
gives the convex-graph conjugate formula under the corresponding
locally convex qualifications. They also give a convex
coderivative composition rule \cite[Theorem~6.3]{NamEtAl24}.
In contrast, the global polar in our trace uses the nonpositive
support sublevel at $(y,-v)$, and its contact equality singles out
supporting pairs of value zero. Our graph-support formula also
identifies which slopes of the original nonconvex relation are
represented after convexification.
The nonlinear chain rule below uses the output perturbation
underlying Z{\u a}linescu's convex-process theorem
\cite[Theorems~2.7.1, 2.7.4 and~2.8.6]{Zalinescu02}.
The convex-graph part is classical marginal calculus; the
slopewise transfer criterion identifies exactly when that
representation is retained for the original nonconvex graph.

For continuous single-valued linear $A$ and proper convex functions,
the range criterion for $f+g\circ A$ is the stable-total-duality
criterion of Li, Fang, G.~L\'opez and M.~A.~L\'opez
\cite[Theorems~5.1--5.2]{LiEtAl09}; see also
\cite[Corollary~5.10]{FangLiYang11}. A tilt has an optimizer precisely
at a slope in $R(\partial(f+g\circ A))$. Our linear specializations
put this criterion in the same framework as the multivalued trace.
The full epigraph identity is the dual-system version of
\cite[Proposition~2.2]{BotWanka06}; see \cite{BurachikEtAl06}
and \cite{BotGradWanka09} for related closedness and stable duality
conditions. Exact representation is also distinct from the
approximate decompositions of \cite{HiriartUrrutyPhelps93}. Recent
work treats bidual regularization of sums \cite{CorreaEtAl25} and
strong duality for infinite convex families \cite{HantouteEtAl26}.
The finite-gap example below isolates the difference between an exact
subdifferential sum rule and a globally exact conjugate formula.

\paragraph{Organization.}
After the preliminaries we prove the general relation trace, then
derive the linear calculus. Section~\ref{sec:nonlinear-chain}
gives the nonlinear chain rule, the convex-process reduction and
the convexification criterion. The final section distinguishes the exact sum rule from global
exact conjugacy. Appendix~\ref{sec:continuity-calculus} gives
direct proofs of the continuity-based calculus rules on
topological vector spaces without assuming Hausdorffness or
local convexity.

\section{Dual-system preliminaries}\label{2}

A \emph{dual system} is a triple $(X,Y,c)$ consisting of two vector
spaces $X$, $Y$ and a bilinear map (coupling, or duality product)
$c=\langle\cdot,\cdot\rangle:X\times Y\to\mathbb{R}$.
A vector topology $\tau$ on $X$ is \emph{compatible with the
duality} $(X,Y)$ if
\[
 (X,\tau)^*=\{x\mapsto\langle x,y\rangle\mid y\in Y\}.
\]
The analogous convention is used for a topology on $Y$ and
for other dual systems. A functional need not have a unique
representative in the paired space.

To a multi-valued operator (or multi-function) $T:X\rightrightarrows Y$
we associate its \emph{values}: $T(x)\subset Y$, $x\in X$; \emph{graph}:
$\operatorname{Graph}T=\{(x,y)\in X\times Y\mid y\in T(x)\}$; \emph{inverse:}
$T^{-1}:Y\rightrightarrows X$, $\operatorname{Graph}(T^{-1})=\{(y,x)\mid(x,y)\in\operatorname{Graph}T\}$;
\emph{domain}: $D(T)\coloneqq\{x\in X\mid T(x)\neq\emptyset\}=\Pr\nolimits_{X}(\operatorname{Graph}T)$;
\emph{range}: $R(T)\coloneqq\{y\in Y\mid y\in T(x)\ \mathrm{for\ some}\ x\in X\}=\Pr\nolimits_{Y}(\operatorname{Graph}T)$;
\emph{direct--image:} $T(A)=\cup\{T(x)\mid x\in A\}\subset Y$, for
$A\subset X$; and \emph{inverse--image:} $T^{-1}(B)=\{x\in X\mid T(x)\cap B\neq\emptyset\}\subset X$,
for $B\subset Y$. Here $\Pr_{X}(x,y)\coloneqq x$ and $\Pr_{Y}(x,y)\coloneqq y$,
$(x,y)\in X\times Y$ are the projections of $X\times Y$ onto $X$
and $Y$, respectively. Recall that $f:X\to\overline{\mathbb{R}}$
is \emph{proper} if $\operatorname{dom}f\coloneqq\{x\in X\mid f(x)<\infty\}$
is nonempty and $f$ does not take the value $-\infty$; $f$ is \emph{convex}
means that for every $x,y\in X$, $t\in[0,1]$, we have $f(tx+(1-t)y)\le tf(x)+(1-t)f(y)$
while observing the conventions: $\infty-\infty=\infty$, $0\cdot\pm\infty=0$,
$\inf\emptyset=+\infty$, $\sup\emptyset=-\infty$.
We write $\Lambda(X)$ for the proper convex functions on $X$, with
no lower semicontinuity requirement. The notation $\arg\min h$
designates the points where $h$ attains a finite global minimum.
For any set $A$, we use $\iota_A$ for the indicator, equal to $0$ on
$A$ and $+\infty$ elsewhere.
\begin{thm}
\label{g} Let $(X,Y,c=\langle\cdot,\cdot\rangle)$ be a dual system.
Let $\phi:X\to\overline{\mathbb{R}}$ and $\psi:Y\to\overline{\mathbb{R}}$
satisfy $\psi\ge\phi^{*}$. Let $M\subset X$ and $I\subset Y$. Define
\begin{equation}
(\phi\oplus\psi)(x,y)\coloneqq\phi(x)+\psi(y),\ (x,y)\in X\times Y\label{eq:-13}
\end{equation}
and set
\begin{equation}
[\phi\oplus\psi=c]\coloneqq\big\{(x,y)\in X\times Y\mid\phi(x)+\psi(y)=\langle x,y\rangle\big\}.\label{eq:-14}
\end{equation}

The following are equivalent:

\medskip{}

\begin{uprightsubpoints}
(i) $\operatorname{Graph}(\partial\phi)\cap(M\times I)=[\phi\oplus\psi=c]\cap(M\times I)$,

\medskip{}

(ii)
\[
\begin{aligned}\partial\phi(M)\cap I\subset & (=)\Pr\nolimits_{Y}\big([\phi\oplus\psi=c]\cap(M\times I)\big)\\
 & =\big\{ y\in I\mid\exists x\in M,\ \phi(x)+\psi(y)=\langle x,y\rangle\big\},
\end{aligned}
\]

(iii) $\operatorname{Epi}(\phi^{*})\cap((\partial\phi(M)\cap I)\times\mathbb{R})\subset\operatorname{Epi}\psi\cap(I\times\mathbb{R})$.
\end{uprightsubpoints}
\end{thm}

Here the \emph{convex subdifferential} of $f:X\rightarrow\overline{\mathbb{R}}$
at $x\in X$ is
\begin{equation}
\partial f(x)\coloneqq\big\{ y\in Y\mid\forall w\in X,\ \left\langle w-x,y\right\rangle +f(x)\leq f(w)\big\}\label{eq:subdifferential}
\end{equation}
when $f(x)\in\mathbb{R}$; and $\partial f(x)\coloneqq\emptyset$
when $f(x)\not\in\mathbb{R}$.

The \emph{epigraph} of $h:Y\to\overline{\mathbb{R}}$ is
\begin{equation}
\operatorname{Epi}h\coloneqq\big\{(y,t)\in Y\times\mathbb{R}\mid h(y)\leq t\big\}.\label{eq:-5}
\end{equation}

The \emph{convex conjugate} of $f$ is
\begin{equation}
f^{*}(y)=\sup\big\{\langle x,y\rangle-f(x)\mid x\in X\big\},\ y\in Y.\label{eq:-4}
\end{equation}
Recall $\operatorname{Graph}(\partial f)=[f\oplus f^{*}=c]$; that
is,
\begin{equation}
(x,y)\in\operatorname{Graph}(\partial f)\ \Leftrightarrow\ f(x)+f^{*}(y)=\langle x,y\rangle,\label{eq:-27}
\end{equation}
whence

\begin{equation}
\partial\phi(M)=\bigcup_{x\in M}\partial\phi(x)=\big\{ y\in Y\mid\exists x\in M,\ \phi(x)\in\mathbb R,\ \phi^{*}(y)=\langle x,y\rangle-\phi(x)\big\}.\label{eq:-1}
\end{equation}

Moreover, recall the Fenchel--Young inequality:
\[
\forall(x,y)\in X\times Y,\ f(x)+f^{*}(y)\ge\langle x,y\rangle.
\]

Since $\psi\ge\phi^{*}$, $[\phi\oplus\psi=c]\subset\operatorname{Graph}(\partial\phi)$;
therefore condition (i) is equivalent to
\begin{equation}
\operatorname{Graph}(\partial\phi)\cap(M\times I)\subset[\phi\oplus\psi=c].\label{eq:-2}
\end{equation}

\begin{lem}
\label{fra} Let $(X,Y,c=\langle\cdot,\cdot\rangle)$ be a dual system.
Let $\phi:X\to\overline{\mathbb{R}}$ and $\psi:Y\to\overline{\mathbb{R}}$
satisfy $\psi\ge\phi^{*}$. Let $M\subset X$ and $I\subset Y$. Then
\begin{equation}
\Pr\nolimits_{Y}\big([\phi\oplus\psi=c]\cap(M\times I)\big)=\partial\phi(M)\cap I\cap[\psi=\phi^{*}],\label{eq:-3}
\end{equation}
where $[\psi=\phi^{*}]\coloneqq\big\{ y\in Y\mid\psi(y)=\phi^{*}(y)\big\}$.
\end{lem}

\begin{proof}
($\subset$) Let $y\in\Pr\nolimits_{Y}\big([\phi\oplus\psi=c]\cap(M\times I)\big)$.
There exists $x\in M$ with $\phi(x)+\psi(y)=\langle x,y\rangle$
and $y\in I$. Hence
\[
\langle x,y\rangle\le\phi(x)+\phi^{*}(y)\le\phi(x)+\psi(y)=\langle x,y\rangle,
\]
so equality holds throughout, and therefore $y\in\partial\phi(M)\cap[\psi=\phi^{*}]$.

($\supset$) Conversely, let $y\in\partial\phi(M)\cap I\cap[\psi=\phi^{*}]$.
Then $\psi(y)=\phi^{*}(y)=\langle x,y\rangle-\phi(x)$, for some $x\in M$.
Therefore $(x,y)\in[\phi\oplus\psi=c]\cap(M\times I)$.
\end{proof}
\begin{lem}
\label{epi} Let $(X,Y,\langle\cdot,\cdot\rangle)$ be a dual system.
Let $\phi:X\to\overline{\mathbb{R}}$ and $\psi:Y\to\overline{\mathbb{R}}$
satisfy $\psi\ge\phi^{*}$. Then
\begin{equation}
\operatorname{Epi}(\phi^{*})\cap\big([\psi=\phi^{*}]\times\mathbb{R}\big)\subset\operatorname{Epi}\psi\subset\operatorname{Epi}(\phi^{*}).\label{eq:-6}
\end{equation}
\end{lem}

\begin{proof}
If $(y,t)\in\operatorname{Epi}(\phi^{*})\cap([\psi=\phi^{*}]\times\mathbb{R})$
then $\psi(y)=\phi^{*}(y)\le t<+\infty$, so, $(y,t)\in\operatorname{Epi}(\psi)$.
The second inclusion is plain due to $\psi\ge\phi^{*}$.
\end{proof}
\begin{proof}[\textbf{\emph{Proof of Theorem \ref{g}}}]
(i) $\Rightarrow$ (ii) is plain, since
\[
\Pr\nolimits_{Y}(\operatorname{Graph}(\partial\phi)\cap(M\times I))=\partial\phi(M)\cap I.
\]

(ii) $\Rightarrow$ (iii) is clear from Lemmas \ref{fra}, \ref{epi},
since
\[
\partial\phi(M)\cap I\subset(=)\partial\phi(M)\cap I\cap[\psi=\phi^{*}]\ \Leftrightarrow\ \partial\phi(M)\cap I\subset[\psi=\phi^{*}]\cap I.
\]

(iii) $\Rightarrow$ (ii) For every $y\in\partial\phi(M)\cap I\subset\operatorname{dom}(\phi^{*})$
we have
\[
(y,\phi^{*}(y))\in\operatorname{Epi}(\phi^{*})\cap((\partial\phi(M)\cap I)\times\mathbb{R})\subset\operatorname{Epi}\psi\cap(I\times\mathbb{R}).
\]
Hence $\psi(y)\le\phi^{*}(y)$ and so, by Lemma \ref{fra},
\[
y\in\partial\phi(M)\cap I\cap[\psi=\phi^{*}]=\Pr\nolimits_{Y}([\phi\oplus\psi=c]\cap(M\times I)).
\]

(ii) $\Rightarrow$ (i) Let $(x,y)\in\operatorname{Graph}(\partial\phi)\cap(M\times I)$.
Then
\[
y\in\Pr\nolimits_{Y}(\operatorname{Graph}(\partial\phi)\cap(M\times I))=\partial\phi(M)\cap I\subset\Pr\nolimits_{Y}([\phi\oplus\psi=c]\cap(M\times I)).
\]
Hence there exists $x'\in M$ with $(x',y)\in[\phi\oplus\psi=c]$,
i.e.,
\[
\phi(x')+\psi(y)=\langle x',y\rangle.
\]
Thus $\psi(y)=\langle x',y\rangle-\phi(x')\le\phi^{*}(y)$, and since
$\psi\ge\phi^{*}$ we get $\psi(y)=\phi^{*}(y)$. Therefore
\[
\phi(x)+\psi(y)=\phi(x)+\phi^{*}(y)=\langle x,y\rangle,
\]
so $(x,y)\in[\phi\oplus\psi=c]$.
\end{proof}

\section{The trace for an arbitrary relation}\label{3}

For $g:U\to\overline{\mathbb{R}}$, and $L:X\rightrightarrows U$,
denote by $g\ld L:X\to\overline{\mathbb{R}}$ the \emph{infimal postcomposition}
of $g$ by $L$, defined as
\begin{equation}
(g\ld L)(x)\coloneqq\inf\big\{ g(u)\mid u\in L(x)\big\},\label{eq:-17}
\end{equation}
with
\[
\operatorname{dom}(g\ld L)=L^{-1}(\operatorname{dom}g)=\big\{ x\in X\mid L(x)\cap\operatorname{dom}g\neq\emptyset\big\},
\]
and by $A_{g}^{L}$ the \emph{attainment set} of $g\ld L$ given by
\begin{equation}
A_{g}^{L}\coloneqq\big\{ x\in X\mid\exists u\in L(x),\ (g\ld L)(x)=g(u)\in\mathbb{R}\big\},\label{eq:-23}
\end{equation}
with
\[
A_{g}^{L}\subset\operatorname{dom}(g\ld L)\subset D(L).
\]

For any relation $N:X\rightrightarrows U$, define its
\emph{polar mapping} $N^\star:V\rightrightarrows Y$ by
\begin{equation}
(v,y)\in\operatorname{Graph}(N^{\star})\ \Leftrightarrow\ \forall(x,u)\in\operatorname{Graph}N,\ \langle x,y\rangle\le\prec u,v\succ.\label{eq:-40}
\end{equation}
Define the operator $N^{\star}\diamond\partial g\diamond N$ by
\begin{equation}
\begin{aligned}
(x,y)&\in\operatorname{Graph}(N^{\star}\diamond\partial g\diamond N)\\
&\Leftrightarrow\ \exists u\in N(x),\ \exists v\in\partial g(u):
\quad y\in N^{\star}(v),\quad \langle x,y\rangle=\prec u,v\succ.
\end{aligned}
\label{eq:-41}
\end{equation}

Clearly $\operatorname{Graph}(N^{\star}\diamond\partial g\diamond N)\subset\operatorname{Graph}(N^{\star}\circ\partial g\circ N)$
where
\begin{equation}
(x,y)\in\operatorname{Graph}(N^{\star}\circ\partial g\circ N)\ \Leftrightarrow\ \exists u\in N(x),\ \exists v\in\partial g(u),\ y\in N^{\star}(v).\label{eq:-42}
\end{equation}

Moreover, if $N$ is a double-cone, i.e., $\mathbb{R}\operatorname{Graph}N=\operatorname{Graph}N$
(in particular if $N$ is linear), then $(v,y)\in\operatorname{Graph}(N^{\star})$
iff $\langle x,y\rangle=\prec u,v\succ$ for all $(x,u)\in\operatorname{Graph}N$.
In this case $N^{\star}=N^{*}$ and $N^{\star}\diamond\partial g\diamond N=N^{\star}\circ\partial g\circ N$.

Set $\phi=g\ld N$ and $\psi=g^*\ld(N^\star)^{-1}$, where
\[
 \psi(y)=\inf_{v:\,y\in N^\star(v)}g^*(v).
\]
Write $A_g^N$ for finite primal attainment as in \eqref{eq:-23},
and $A_{g^*}^{(N^\star)^{-1}}$ for the slopes where this dual
infimum is finite and attained. Weak duality gives $\phi^*\le\psi$:
if $y\in N^\star(v)$, then
$\langle x,y\rangle-g(u)\le\prec u,v\succ-g(u)\le g^*(v)$
for every $(x,u)\in\operatorname{Graph}N$. Taking suprema over
the graph and then the infimum over $v$ proves the inequality.

We call $\operatorname{Graph}(N^\star\diamond\partial g\diamond N)$
the \emph{trace} of $\operatorname{Graph}\partial\phi$ represented
through $N$. The following theorem identifies this set exactly.

\begin{thm}
\label{RgN} Let $(X,Y,\langle\cdot,\cdot\rangle)$, $(U,V,\,\prec\!\!\cdot,\cdot\!\!\succ)$
be dual systems, let $g:U\to\overline{\mathbb{R}}$, and let $N:D(N)\subset X\rightrightarrows U$.
Set $\phi=g\ld N$ and $\psi=g^*\ld(N^\star)^{-1}$. Then
\begin{equation}
\operatorname{Graph}(N^{\star}\diamond\partial g\diamond N)=\operatorname{Graph}(\partial(g\ld N))\cap\big(A_{g}^{N}\times(A_{g^{*}}^{(N^{\star})^{-1}}\cap[(g\ld N)^{*}=g^{*}\ld(N^{\star})^{-1}])\big).\label{eq:-44}
\end{equation}
Equivalently,
\begin{equation}\label{eq:-43}
\operatorname{Graph}(N^\star\diamond\partial g\diamond N)
=[\phi\oplus\psi=c]\cap(A_g^N\times A_{g^*}^{(N^\star)^{-1}}).
\end{equation}

In particular, if $N$ is single-valued and $g\circ N$ is extended
by $+\infty$ off $D(N)$, then
\begin{equation}
\operatorname{Graph}(N^{\star}\diamond\partial g\diamond N)=\operatorname{Graph}(\partial(g\circ N))\cap\big(X\times(A_{g^{*}}^{(N^{\star})^{-1}}\cap[(g\circ N)^{*}=g^{*}\ld(N^{\star})^{-1}])\big).\label{eq:-21}
\end{equation}

\medskip

Here $\partial(g\ld N)$, $\partial(g\circ N)$ are taken with respect
to $(X,Y,\langle\cdot,\cdot\rangle)$, $\partial g$ with respect
to $(U,V,\,\prec\!\!\!\cdot,\cdot\!\!\!\succ)$, $N^{\star}$ is the
polar mapping of $N$ defined by \eqref{eq:-40}.
\end{thm}

\begin{proof}
($\subset$) If $(x,y)\in\operatorname{Graph}(N^{\star}\diamond\partial g\diamond N)$,
then there exist $u\in N(x)$ and $v\in\partial g(u)$ with $y\in N^{\star}(v)$
and $\prec u,v\succ=\langle x,y\rangle$. We have
\[
\psi(y)\le g^{*}(v)=\prec u,v\succ-g(u)\le\langle x,y\rangle-\phi(x)\le\phi^{*}(y)\le\psi(y),
\]
where $\phi=g\ld N$, $\psi=g^{*}\ld(N^{\star})^{-1}$. Hence $g(u)=\phi(x)$,
$\phi^{*}(y)=\psi(y)=g^{*}(v)$, and $\phi(x)+\phi^{*}(y)=\langle x,y\rangle$.
Consequently, $(x,y)$ is an element of the right-hand side of (\ref{eq:-44}).

($\supset$) Let $(x,y)\in\operatorname{Graph}(\partial\phi)\cap\big(A_{g}^{N}\times(A_{g^{*}}^{(N^{\star})^{-1}}\cap[\phi^{*}=\psi])\big)$.
There exist $u\in N(x)$ and $v\in V$ with $y\in N^{\star}(v)$ such
that $\phi(x)=g(u)$ and $\phi^{*}(y)=\psi(y)=g^{*}(v)$. Since $(x,y)\in\operatorname{Graph}(\partial\phi)$,
\[
g(u)+g^{*}(v)=\phi(x)+\phi^{*}(y)=\langle x,y\rangle\le\prec u,v\succ.
\]
Thus $v\in\partial g(u)$ and $\langle x,y\rangle=\prec u,v\succ$,
so $(x,y)\in\operatorname{Graph}(N^{\star}\diamond\partial g\diamond N)$.

When $N$ is single-valued $g\ld N=g\circ N$ and $A_{g}^{N}=[g\circ N\in\mathbb{R}]\supset D(\partial(g\circ N))$
which makes (\ref{eq:-44}) transform into (\ref{eq:-21}).
\end{proof}
Note in general that
\begin{equation}
\begin{aligned}A_{g^{*}}^{(N^{\star})^{-1}}\cap[(g\ld N)^{*}=g^{*}\ld(N^{\star})^{-1}]= & A_{g^{*}}^{(N^{\star})^{-1}}\cap[(g\ld N)^{*}=g^{*}\ld(N^{\star})^{-1}\in\mathbb{R}]\\
=\big\{ y\in Y\mid(g\ld N)^{*}(y) & =\min\{g^{*}(v)\mid y\in N^{\star}(v)\}\in\mathbb{R}\big\}.
\end{aligned}
\label{eq:-11}
\end{equation}

\begin{rem}[A multivalued trace with both retained and missing slopes]
\label{ex:mixed-fiber-trace}
Let the two dual systems be the usual pairing on $\mathbb R$ and
let $g(u)=u$. Consider
\[
 N(x)=
 \begin{cases}
 [|x|,|x|+1],&x\ge0,\\
 (|x|,|x|+1],&x<0.
 \end{cases}
\]
The graph is nonconvex: the two upper endpoints over $x=-2$ and
$x=2$ have a midpoint above the fiber at $0$. The marginal is
$\phi(x)=|x|$ everywhere, but the fiber infimum is attained exactly
when $x\ge0$. Since $g^*=\iota_{\{1\}}$ and $N^\star(1)=[-1,1]$,
\[
 \psi=g^*\ld(N^\star)^{-1}=\iota_{[-1,1]}=\phi^*,
 \qquad A_{g^*}^{(N^\star)^{-1}}=[-1,1].
\]
Indeed, the polar inequality for $v=1$ is $xy\le u$ for every
$u\in N(x)$, equivalently $xy\le |x|$ for all $x$. Thus the dual
test is satisfied at every marginal subgradient; only primal
attainment can remove slopes. By \eqref{eq:-44},
\[
 (N^\star\diamond\partial g\diamond N)(x)=
 \begin{cases}
 \{1\},&x>0,\\
 [-1,1],&x=0,\\
 \varnothing,&x<0.
 \end{cases}
\]
Closing the lower endpoint of every fiber leaves the marginal and
the dual tests unchanged but restores the missing slopes $\{-1\}$
on $x<0$. This shows why the marginal and dual values alone do
not determine the trace.
\end{rem}

\begin{thm}
\label{gN} Let $(X,Y,\langle\cdot,\cdot\rangle)$, $(U,V,\,\prec\!\!\cdot,\cdot\!\!\succ)$
be dual systems, let $g:U\to\overline{\mathbb{R}}$, and let $N:D(N)\subset X\rightrightarrows U$.
The following are equivalent:

\medskip

\begin{uprightsubpoints}
(i) $\operatorname{Graph}(N^{\star}\diamond\partial g\diamond N)=\operatorname{Graph}(\partial(g\ld N))$.

\medskip

(ii) $\operatorname{Graph}(\partial(g\ld N))\subset A_{g}^{N}\times(A_{g^{*}}^{(N^{\star})^{-1}}\cap[(g\ld N)^{*}=g^{*}\ld(N^{\star})^{-1}])$.

\medskip

(iii) For every $(x,y)\in\operatorname{Graph}(\partial(g\ld N))$
there exist $u\in N(x)$ and $v\in(N^{\star})^{-1}(y)$ with $(g\ld N)(x)=g(u)$
and $(g\ld N)^*(y)\ge g^*(v)$.
\end{uprightsubpoints}

\medskip

Here $\partial(g\ld N)$ is taken with respect to $(X,Y,\langle\cdot,\cdot\rangle)$,
$\partial g$ with respect to $(U,V,\,\prec\!\!\!\cdot,\cdot\!\!\!\succ)$,
and $N^{\star}$ is the polar mapping of $N$ (see (\ref{eq:-40})).
\end{thm}

\begin{proof}
Let $\phi=g\ld N$ and $\psi=g^*\ld(N^\star)^{-1}$.
Equation \eqref{eq:-44} gives (i)$\Leftrightarrow$(ii). If
(ii) holds, choose an attaining $v$ for $\psi(y)=\phi^*(y)$.
Conversely, the witness in (iii) gives
$\phi^*(y)\ge g^*(v)\ge\psi(y)\ge\phi^*(y)$; the common
value is finite since $y\in\partial\phi(x)$. This proves
(ii)$\Leftrightarrow$(iii).
\end{proof}
The corresponding equality over attained fibers is as follows.
\begin{thm}
\label{gNi} Let $(X,Y,\langle\cdot,\cdot\rangle)$, $(U,V,\,\prec\!\!\cdot,\cdot\!\!\succ)$
be dual systems, let $g:U\to\overline{\mathbb{R}}$, and let $N:D(N)\subset X\rightrightarrows U$.
The following are equivalent:

\medskip

\begin{uprightsubpoints}
(i) $\operatorname{Graph}(N^{\star}\diamond\partial g\diamond N)=\operatorname{Graph}(\partial(g\ld N))\cap(A_{g}^{N}\times Y)$.

\medskip

(ii) $\partial(g\ld N)(A_{g}^{N})\subset A_{g^{*}}^{(N^{\star})^{-1}}\cap[(g\ld N)^{*}=g^{*}\ld(N^{\star})^{-1}]$.

\medskip

(iii) For every $y\in\partial(g\ld N)(A_{g}^{N})$ there exists
$v\in(N^{\star})^{-1}(y)$ with $(g\ld N)^*(y)\ge g^*(v)$.
\end{uprightsubpoints}

\medskip

Here $\partial(g\ld N)$ is taken with respect to $(X,Y,\langle\cdot,\cdot\rangle)$,
$\partial g$ with respect to $(U,V,\,\prec\!\!\!\cdot,\cdot\!\!\!\succ)$,
and $N^{\star}$ is the polar mapping of $N$ (see (\ref{eq:-40})).
\end{thm}

\begin{proof}
By \eqref{eq:-44}, equality in (i) holds exactly when every
slope in $\partial(g\ld N)(A_g^N)$ passes the dual test in
(ii). For each such slope the value $(g\ld N)^*(y)$ is finite,
and the same weak-duality inequalities as in
Theorem~\ref{gN} give (ii)$\Leftrightarrow$(iii).
\end{proof}

\section{Linear relations and composition}

\begin{thm}
\label{gen} Let $(X,Y,c=\langle\cdot,\cdot\rangle)$, $(U,V,\,\prec\!\!\!\cdot,\cdot\!\!\!\succ)$
be dual systems. Let $g:U\to\overline{\mathbb{R}}$, and let $L:D(L)\subset X\rightrightarrows U$
be linear (i.e., $\operatorname{Graph}L$ is a linear subspace of
$X\times U$). Define the operator $L^{*}\circ\partial g\circ L:X\rightrightarrows Y$
by
\begin{equation}
(x,y)\in\operatorname{Graph}(L^{*}\circ\partial g\circ L)\ \Leftrightarrow\ \exists u\in L(x),\ \exists v\in\partial g(u),\ y\in L^{*}(v).\label{eq:-18}
\end{equation}
Then
\begin{equation}
(g\ld L)^{*}\le g^{*}\ld(L^{*})^{-1},\label{eq:-36}
\end{equation}
\begin{equation}
\begin{aligned}\operatorname{Graph}(L^{*}\circ\partial g\circ L) & =\big[(g\ld L)\oplus(g^{*}\ld(L^{*})^{-1})=c\big]\cap(A_{g}^{L}\times A_{g^{*}}^{(L^{*})^{-1}})\\
 & \subset\operatorname{Graph}(\partial(g\ld L)),
\end{aligned}
\label{eq:-35}
\end{equation}
and
\begin{equation}
R(L^{*}\circ\partial g\circ L)\subset A_{g^{*}}^{(L^{*})^{-1}}.\label{eq:-16}
\end{equation}

Here $\partial(g\ld L)$ is taken with respect to $(X,Y,\langle\cdot,\cdot\rangle)$
(so $\operatorname{Graph}(\partial(g\ld L))\subset X\times Y$) and
$\partial g$ with respect to $(U,V,\,\prec\!\!\cdot,\cdot\!\!\succ)$.
The adjoint $L^{*}:V\rightrightarrows Y$ is defined by
\begin{equation}
(v,y)\in\operatorname{Graph}(L^{*})\ \Leftrightarrow\ \forall(x,u)\in\operatorname{Graph}L,\ \langle x,y\rangle=\prec\!u,v\!\succ;\label{eq:-19}
\end{equation}
and
\begin{equation}
(g^{*}\ld(L^{*})^{-1})(y)=\inf\big\{ g^{*}(w)\mid y\in L^{*}(w)\big\},\ y\in Y,\label{eq:-37}
\end{equation}
\begin{equation}
\begin{aligned}A_{g^{*}}^{(L^{*})^{-1}} & =\big\{ y\in Y\mid\exists v\in V,\ y\in L^{*}(v),\ (g^{*}\ld(L^{*})^{-1})(y)=g^{*}(v)\in\mathbb{R}\big\}\\
 & \subset\operatorname{dom}(g^{*}\ld(L^{*})^{-1})\subset R(L^{*}).
\end{aligned}
\label{eq:-7}
\end{equation}
\end{thm}

\begin{proof}
Let $\phi=g\ld L$ and $\psi=g^{*}\ld(L^{*})^{-1}$. For every $y\in Y$,
any $x\in X$, $u\in L(x)$, and $w\in(L^{*})^{-1}(y)$, one has
\[
\langle x,y\rangle=\prec\!u,w\!\succ.
\]
Hence $\phi^{*}\le\psi$, since for every $y\in Y$ and $w\in(L^{*})^{-1}(y)$
\begin{equation}
\phi^{*}(y)=\sup_{x\in X}\big\{\langle x,y\rangle-\phi(x)\big\}=\sup_{x\in X}\sup_{u\in L(x)}\big\{\prec\!u,w\!\succ-g(u)\big\}\le g^{*}(w).\label{eq:-8}
\end{equation}

If $(x,y)\in\operatorname{Graph}(L^{*}\circ\partial g\circ L)$ then
there exist $u\in L(x)$, $v\in\partial g(u)$ with $y\in L^{*}(v)$.
Hence
\[
\psi(y)\le g^{*}(v)=\prec\!u,v\!\succ-g(u)=\langle x,y\rangle-g(u)\le\langle x,y\rangle-\phi(x),
\]
Combining with $\phi^{*}\le\psi$ and Fenchel--Young yields $\phi(x)+\psi(y)=\langle x,y\rangle$
and forces $\phi(x)=g(u)\in\mathbb{R}$, $\psi(y)=g^{*}(v)\in\mathbb{R}$,
so $(x,y)\in[\phi\oplus\psi=c]\cap(A_{g}^{L}\times A_{g^{*}}^{(L^{*})^{-1}})$.

Conversely, if $(x,y)\in[\phi\oplus\psi=c]\cap(A_{g}^{L}\times A_{g^{*}}^{(L^{*})^{-1}})$
then $\phi(x)+\psi(y)=\langle x,y\rangle$ and there exist $u\in L(x)$,
$v\in(L^{*})^{-1}(y)$ such that $\phi(x)=g(u)$ and $\psi(y)=g^{*}(v)$.
Thus
\[
g(u)+g^{*}(v)=\phi(x)+\psi(y)=\langle x,y\rangle=\prec\!u,v\!\succ,
\]
i.e., $(u,v)\in\operatorname{Graph}(\partial g)$. Therefore $(x,y)\in\operatorname{Graph}(L^{*}\circ\partial g\circ L)$.

Hence
\[
\operatorname{Graph}(L^{*}\circ\partial g\circ L)=\big[\phi\oplus\psi=c\big]\cap(A_{g}^{L}\times A_{g^{*}}^{(L^{*})^{-1}})\subset\operatorname{Graph}(\partial\phi),
\]
since $\psi\ge\phi^{*}$. In particular $R(L^{*}\circ\partial g\circ L)\subset A_{g^{*}}^{(L^{*})^{-1}}$
and (\ref{eq:-35}), (\ref{eq:-16}) are proved.
\end{proof}
In convex analysis, a ``chain rule'' for $g$ and $L$ is the assertion
that the subdifferential of $g\ld L$ is obtained by transporting
subgradients of $g$ through $L$ and its adjoint $L^{*}$:
\begin{equation}
\forall x\in X,\ \quad\partial(g\ld L)(x)=(L^{*}\circ\partial g\circ L)(x).\label{eq:-38}
\end{equation}

For a proper convex cost $g$, continuity at some point of
$R(L)\cap\operatorname{dom}g$ in a locally convex topology
compatible with $(U,V)$ gives dual exactness with attainment
at every finite conjugate value; see Theorem~\ref{CC} below.
It gives the chain rule on $A_g^L$, not necessarily on all of
$D(\partial(g\ld L))$. The full rule \eqref{eq:-38} requires in
addition that the finite fiber minimum be attained at each
point of $D(\partial(g\ld L))$, as is automatic if $L$ is
single-valued. For example, with the usual real pairings,
$L(x)=\mathbb R$ for every $x$ and $g(u)=e^u$, the marginal is
identically zero, but no fiber minimum is attained, so the
transported subdifferential is empty. For classical qualified
chain rules, see
\cite{Rockafellar66,Rockafellar70,RockafellarWets98,Zalinescu02}.

Without these hypotheses, one has the inclusions in \eqref{eq:-35}:
\[
D(L^{*}\circ\partial g\circ L)\subset A_{g}^{L},\quad(L^{*}\circ\partial g\circ L)(x)\subset\partial(g\ld L)(x)\cap A_{g^{*}}^{(L^{*})^{-1}}\ (x\in X),
\]
and equality need not hold everywhere. It is therefore natural to
characterize when these inclusions (and suitable relaxations of them)
upgrade to equalities.
\begin{thm}
\label{gL} Let $(X,Y,\langle\cdot,\cdot\rangle)$, $(U,V,\,\prec\!\!\!\cdot,\cdot\!\!\!\succ)$
be dual systems. Let $g:U\to\overline{\mathbb{R}}$, let $L:D(L)\subset X\rightrightarrows U$
be linear (i.e., $\operatorname{Graph}L$ is a linear subspace of
$X\times U$). The following are equivalent:

\medskip{}

\begin{uprightsubpoints}
(i) $\operatorname{Graph}(\partial(g\ld L))\cap(A_{g}^{L}\times A_{g^{*}}^{(L^{*})^{-1}})=\operatorname{Graph}(L^{*}\circ\partial g\circ L)$.

\medskip{}

(ii) $\partial(g\ld L)(A_{g}^{L})\cap A_{g^{*}}^{(L^{*})^{-1}}\subset(=)R(L^{*}\circ\partial g\circ L)$.

\medskip{}

(iii) $\operatorname{Epi}((g\ld L)^{*})\cap\big((\partial(g\ld L)(A_{g}^{L})\cap A_{g^{*}}^{(L^{*})^{-1}})\times\mathbb{R}\big)\subset(L^{*}\times\operatorname{id}_{\mathbb{R}})(\operatorname{Epi}(g^{*}))$.
\end{uprightsubpoints}

\medskip{}
 Here $\partial(g\ld L)$ is taken with respect to $(X,Y,\langle\cdot,\cdot\rangle)$,
$\partial g$ with respect to $(U,V,\,\prec\!\!\!\cdot,\cdot\!\!\!\succ)$,
$(L^{*}\times\operatorname{id}_{\mathbb{R}})(v,t)\coloneqq L^{*}(v)\times\{t\}$
for $v\in V$, $t\in\mathbb{R}$; and $L^{*}$ is the adjoint of $L$.
\end{thm}

\begin{proof}
We use Theorem \ref{g} for $\phi=g\ld L$, $\psi=g^{*}\ld(L^{*})^{-1}$,
and $M=A_{g}^{L}$, $I=A_{g^{*}}^{(L^{*})^{-1}}$ given in (\ref{eq:-23}),
(\ref{eq:-7}).

By Theorem \ref{g} and since $\operatorname{Epi}(\phi^{*})\cap((\partial\phi(A_{g}^{L})\cap A_{g^{*}}^{(L^{*})^{-1}})\times\mathbb{R})\subset A_{g^{*}}^{(L^{*})^{-1}}\times\mathbb{R}$,
to prove the equivalence of (i)--(iii) it suffices to show:
\begin{equation}
\operatorname{Epi}\psi\cap(A_{g^{*}}^{(L^{*})^{-1}}\times\mathbb{R})\subset(L^{*}\times\operatorname{id}\,\!_{\mathbb{R}})(\operatorname{Epi}(g^{*}))\subset\operatorname{Epi}\psi.\label{eq:-9}
\end{equation}
Indeed, if $(y,t)\in\operatorname{Epi}(\psi)\cap(A_{g^{*}}^{(L^{*})^{-1}}\times\mathbb{R})$,
then $y\in A_{g^{*}}^{(L^{*})^{-1}}$ and $\psi(y)\le t<+\infty$.
From $y\in A_{g^{*}}^{(L^{*})^{-1}}$ there exists $v\in V$ with
$y\in L^{*}(v)$ and $\psi(y)=g^{*}(v)\le t$. Hence $(v,t)\in\operatorname{Epi}(g^{*})$
and $(y,t)\in(L^{*}\times\operatorname{id}\,\!_{\mathbb{R}})(v,t)\subset(L^{*}\times\operatorname{id}\,\!_{\mathbb{R}})(\operatorname{Epi}(g^{*}))$.

The second inclusion follows from $(y,t)\in(L^{*}\times\operatorname{id}\,\!_{\mathbb{R}})(\operatorname{Epi}(g^{*}))$
iff there exists $v\in V$ with $y\in L^{*}(v)$ and $g^{*}(v)\le t$,
and $\psi(y)\le g^{*}(v)$.
\end{proof}
\begin{thm}
\label{gLI} Let $(X,Y,\langle\cdot,\cdot\rangle)$, $(U,V,\,\prec\!\!\!\cdot,\cdot\!\!\!\succ)$
be dual systems. Let $g:U\to\overline{\mathbb{R}}$, let $L:D(L)\subset X\rightrightarrows U$
be linear, and let $I\subset Y$ with $A_{g^{*}}^{(L^{*})^{-1}}\subset I$.
The following are equivalent:

\medskip{}

\begin{uprightsubpoints}
(i) $\operatorname{Graph}(\partial(g\ld L))\cap(A_{g}^{L}\times I)=\operatorname{Graph}(L^{*}\circ\partial g\circ L)$.

\medskip{}

(ii) $\partial(g\ld L)(A_{g}^{L})\cap I\subset(=)R(L^{*}\circ\partial g\circ L)$.

\medskip{}

(iii) $\operatorname{Epi}((g\ld L)^{*})\cap\big((\partial(g\ld L)(A_{g}^{L})\cap I)\times\mathbb{R}\big)\subset(L^{*}\times\operatorname{id}_{\mathbb{R}})(\operatorname{Epi}(g^{*}))$.
\end{uprightsubpoints}

\medskip{}

Here $\partial(g\ld L)$ is taken with respect to $(X,Y,\langle\cdot,\cdot\rangle)$,
$\partial g$ with respect to $(U,V,\,\prec\!\!\!\cdot,\cdot\!\!\!\succ)$,
$(L^{*}\times\operatorname{id}_{\mathbb{R}})(v,t)\coloneqq L^{*}(v)\times\{t\}$
for $v\in V$, $t\in\mathbb{R}$; and $L^{*}$ is the adjoint of $L$.
\end{thm}

\begin{proof}
Put $\phi=g\ld L$, $\psi=g^*\ld(L^*)^{-1}$,
$S=\partial\phi(A_g^L)\cap I$, and
\[
 E=\{y\in Y\mid \exists v\in V,\ y\in L^*(v),\
             \phi^*(y)=g^*(v)\in\mathbb R\}.
\]
By weak duality, $E=A_{g^*}^{(L^*)^{-1}}\cap[\phi^*=\psi]$,
so $E\subset I$. The linear trace formula \eqref{eq:-12} makes
(i) equivalent to $S\subset E$, and its projection gives
$R(L^*\circ\partial g\circ L)=S\cap E$, yielding the same test
for (ii).

For $y\in S$, the value $\phi^*(y)$ is finite. If (iii) holds,
apply it at $(y,\phi^*(y))$ to get $v$ with $y\in L^*(v)$ and
$g^*(v)\le\phi^*(y)$. Weak duality forces equality, so $y\in E$.
Conversely, for $y\in S\subset E$, the witness $v$ gives
$(v,t)\in\operatorname{Epi}(g^*)$ for all $t\ge\phi^*(y)$.
This proves (iii).
\end{proof}

\begin{cor}
\label{gLY} Let $(X,Y,\langle\cdot,\cdot\rangle)$, $(U,V,\,\prec\!\!\!\cdot,\cdot\!\!\!\succ)$
be dual systems. Let $g:U\to\overline{\mathbb{R}}$ and let $L:D(L)\subset X\rightrightarrows U$
be linear. The following are equivalent:

\medskip{}

\begin{uprightsubpoints}
(i) $\operatorname{Graph}(\partial(g\ld L))\cap(A_{g}^{L}\times Y)=\operatorname{Graph}(L^{*}\circ\partial g\circ L)$.

\medskip{}

(ii) $\partial(g\ld L)(A_{g}^{L})\subset(=)R(L^{*}\circ\partial g\circ L)$.

\medskip{}

(iii) $\operatorname{Epi}((g\ld L)^{*})\cap\big(\partial(g\ld L)(A_{g}^{L})\times\mathbb{R}\big)\subset(L^{*}\times\operatorname{id}_{\mathbb{R}})(\operatorname{Epi}(g^{*}))$.
\end{uprightsubpoints}

\medskip{}

Here $\partial(g\ld L)$ is taken with respect to $(X,Y,\langle\cdot,\cdot\rangle)$,
$\partial g$ with respect to $(U,V,\,\prec\!\!\!\cdot,\cdot\!\!\!\succ)$,
$(L^{*}\times\operatorname{id}_{\mathbb{R}})(v,t)\coloneqq L^{*}(v)\times\{t\}$
for $v\in V$, $t\in\mathbb{R}$; and $L^{*}$ is the adjoint of $L$.
\end{cor}

\begin{thm}
\label{f+gL-Y} Let $(X,Y,\langle\cdot,\cdot\rangle)$, $(U,V,\,\prec\!\!\cdot,\cdot\!\!\succ)$
be dual systems. Let $f:X\to\overline{\mathbb{R}}$ and
$h:U\to\overline{\mathbb{R}}$ be proper, and let $\mathscr{L}:D(\mathscr{L})\subset X\rightrightarrows U$
be linear. The following are equivalent:

\medskip{}

\begin{uprightsubpoints}
(i) $\operatorname{Graph}(\partial(f+h\ld\mathscr{L}))\cap(A_{h}^{\mathscr{L}}\times Y)=\operatorname{Graph}(\partial f+\mathscr{L}^{*}\circ\partial h\circ\mathscr{L})$.

\medskip{}

(ii) $\partial(f+h\ld\mathscr{L})(A_{h}^{\mathscr{L}})\subset(=)R(\partial f+\mathscr{L}^{*}\circ\partial h\circ\mathscr{L})$.

\medskip{}

(iii)
\[
\begin{aligned}\operatorname{Epi} & \big((f+h\ld\mathscr{L})^{*}\big)\cap\big(\partial(f+h\ld\mathscr{L})(A_{h}^{\mathscr{L}})\times\mathbb{R}\big)\\
 & \quad\subset\Big\{(y,t)\in Y\times\mathbb{R}\ \Big|\ \exists\,(v,w)\in\operatorname{Graph}(\mathscr{L}^{*}),\ f^{*}(y-w)+h^{*}(v)\le t\Big\}\\
 & \quad=\operatorname{Epi}(f^*)+(\mathscr L^*\times\operatorname{id}_{\mathbb R})(\operatorname{Epi}h^*).
\end{aligned}
\]
\end{uprightsubpoints}

Here $\partial(f+h\ld\mathscr{L})$ is taken with respect to $(X,Y,\langle\cdot,\cdot\rangle)$,
$\partial h$ with respect to $(U,V,\prec\!\cdot,\cdot\!\succ)$,
$(\mathscr{L}^{*}\times\operatorname{id}_{\mathbb{R}})(v,t)=\mathscr{L}^{*}(v)\times\{t\}$
for $v\in V$, $t\in\mathbb{R}$; and $\mathscr{L}^{*}:V\rightrightarrows Y$
is the adjoint of $\mathscr{L}$.
\end{thm}

\begin{proof}
We apply Corollary \ref{gLY} for the dual systems $(X,Y,\langle\cdot,\cdot\rangle)$,
$(X\times U,Y\times V,C)$, where
\[
C((x,u),(y,v))\coloneqq\langle x,y\rangle+\prec u,v\succ,
\]
$g(x,u)\coloneqq f(x)+h(u)$, $L:D(L)=D(\mathscr{L})\subset X\rightrightarrows X\times U$,
$L(x)=\{x\}\times\mathscr{L}(x)$, and
\[
(g\ld L)(x)\coloneqq\inf\{g(z,u)\mid(z,u)\in L(x)\}=f(x)+(h\ld\mathscr{L})(x).
\]
We have $g^{*}(y,v)\coloneqq f^{*}(y)+h^{*}(v)$ for $y\in Y$, $v\in V$;
$\partial g(x,u)=\partial f(x)\times\partial h(u)$ for $x\in X$,
$u\in U$; $L^{*}:Y\times V\rightrightarrows Y$ with $L^{*}(y,v)=y+\mathscr{L}^{*}(v)$
(direct verification). Moreover,
\[
(x,(z,u))\in\operatorname{Graph}(L)\ \Leftrightarrow\ z=x,\ (x,u)\in\operatorname{Graph}(\mathscr{L}),
\]
and
\[
L^*\circ\partial g\circ L=\partial f+\mathscr L^*\circ\partial h\circ\mathscr L.
\]
Indeed, membership of $(x,y)$ in either graph amounts to the
existence of $u\in\mathscr L(x)$, $w\in\partial f(x)$, and
$v\in\partial h(u)$ such that $y-w\in\mathscr L^*(v)$.
Moreover,
\[
\begin{aligned}A_g^L
 &=\big\{x\in X\mid \exists(z,u)\in L(x),\ (g\ld L)(x)=g(z,u)\in\mathbb R\big\}\\
 &=\big\{x\in X\mid \exists u\in\mathscr L(x),\
 f(x)+(h\ld\mathscr L)(x)=f(x)+h(u)\in\mathbb R\big\}.
\end{aligned}
\]
Hence
\begin{equation}
A_{h}^{\mathscr{L}}\cap[f\in\mathbb{R}]=A_{g}^{L}\cap[f\in\mathbb{R}],\label{eq:-34}
\end{equation}
where $[f\in\mathbb{R}]\coloneqq\{x\in X\mid f(x)\in\mathbb{R}\}$.

In this case subpoints (i), (ii), (iii) of Corollary \ref{gLY} translate
into our subpoints (i), (ii), (iii) respectively, because $D(\partial(g\ld L))\subset[g\ld L\in\mathbb{R}]\subset[f\in\mathbb{R}]$
and by (\ref{eq:-34}); moreover, the second term in (iii) is $(L^{*}\times\operatorname{id}_{\mathbb{R}})(\operatorname{Epi}(g^{*}))=\operatorname{Epi}(f^{*})+(\mathscr{L}^{*}\times\operatorname{id}_{\mathbb{R}})(\operatorname{Epi}(h^{*}))$.
\end{proof}
For a partially defined single-valued map, $g\circ L$ denotes the
usual composition on $D(L)$, extended by $+\infty$ off $D(L)$.
With this convention,
\begin{equation}
(g\ld L)(x)=(g\circ L)(x)\coloneqq g(L(x)),\ \operatorname{dom}((g\ld L))=L^{-1}(\operatorname{dom}g),\label{eq:-10}
\end{equation}
\begin{equation}
A_{g}^{L}=\{x\in D(L)\mid g(L(x))\in\mathbb{R}\}\supset D(\partial(g\circ L)).\label{eq:-20}
\end{equation}

In this case Theorem \ref{f+gL-Y} specializes accordingly.

\medskip{}

\begin{thm}
\label{f+gLs} Let $(X,Y,\langle\cdot,\cdot\rangle)$, $(U,V,\,\prec\!\!\cdot,\cdot\!\!\succ)$
be dual systems. Let $f:X\to\overline{\mathbb{R}}$ and
$h:U\to\overline{\mathbb{R}}$ be proper, and let $\mathscr{L}:D(\mathscr{L})\subset X\to U$ be a single-valued
linear map. The following are equivalent:

\medskip{}

\begin{uprightsubpoints}
(i) $\operatorname{Graph}(\partial(f+h\circ\mathscr{L}))=\operatorname{Graph}(\partial f+\mathscr{L}^{*}\circ\partial h\circ\mathscr{L})$,

\medskip{}

(ii) $R(\partial(f+h\circ\mathscr{L}))\subset(=)R(\partial f+\mathscr{L}^{*}\circ\partial h\circ\mathscr{L})$,

\medskip{}

(iii)
\[
\begin{aligned}\operatorname{Epi} & \big((f+h\circ\mathscr{L})^{*}\big)\cap\big(R(\partial(f+h\circ\mathscr{L}))\times\mathbb{R}\big)\\
 & \quad\subset\big\{(y,t)\in Y\times\mathbb{R}\ \Big|\ \exists\,(v,w)\in\operatorname{Graph}(\mathscr{L}^{*}),\ f^{*}(y-w)+h^{*}(v)\le t\big\}\\
 & \quad=\operatorname{Epi}(f^*)+(\mathscr L^*\times\operatorname{id}_{\mathbb R})(\operatorname{Epi}h^*).
\end{aligned}
\]
\end{uprightsubpoints}

Here $\partial(f+h\ld\mathscr{L})$ is taken with respect to $(X,Y,\langle\cdot,\cdot\rangle)$,
$\partial h$ with respect to $(U,V,\prec\!\cdot,\cdot\!\succ)$,
$(\mathscr{L}^{*}\times\operatorname{id}_{\mathbb{R}})(v,t)=\mathscr{L}^{*}(v)\times\{t\}$
for $v\in V$, $t\in\mathbb{R}$; and $\mathscr{L}^{*}:V\rightrightarrows Y$
is the adjoint of $\mathscr{L}$.
\end{thm}

\begin{thm}
\label{gLs} Let $(X,Y,\langle\cdot,\cdot\rangle)$, $(U,V,\,\prec\!\!\cdot,\cdot\!\!\succ)$
be dual systems, let $g:U\to\overline{\mathbb{R}}$, and let $L:D(L)\subset X\to U$
be a single-valued linear map. The following are equivalent:

\medskip{}

\begin{uprightsubpoints}
(i) $\partial(g\circ L)=L^{*}\circ\partial g\circ L$,

\medskip{}

(ii) $R(\partial(g\circ L))\subset(=)R(L^{*}\circ\partial g\circ L)$,

\medskip{}

(iii) $\operatorname{Epi}((g\circ L)^{*})\cap(R(\partial(g\circ L))\times\mathbb{R})\subset(L^{*}\times\operatorname{id}_{\mathbb{R}})(\operatorname{Epi}(g^{*}))$.
\end{uprightsubpoints}

\medskip{}

Here $\partial(g\ld L)$ is taken with respect to $(X,Y,\langle\cdot,\cdot\rangle)$,
$\partial g$ with respect to $(U,V,\,\prec\!\!\!\cdot,\cdot\!\!\!\succ)$,
$(L^{*}\times\operatorname{id}_{\mathbb{R}})(v,t)\coloneqq L^{*}(v)\times\{t\}$
for $v\in V$, $t\in\mathbb{R}$; and $L^{*}$ is the adjoint of $L$.
\end{thm}

\begin{proof}
Since $L$ is single-valued, $g\ld L=g\circ L$ and $A_{g}^{L}\supset D(\partial(g\circ L))$.
Therefore
\[
\operatorname{Graph}(\partial(g\circ L))\cap(A_{g}^{L}\times Y)=\operatorname{Graph}(\partial(g\circ L)),
\]
\[
\partial(g\circ L)(A_g^L)=R(\partial(g\circ L)).
\]
Corollary \ref{gLY} completes the proof.
\end{proof}
\begin{thm}[The sum rule on realized slopes]
\label{f+g}
Let $(X,Y,\langle\cdot,\cdot\rangle)$ be a dual system and let
$f,g:X\to\overline{\mathbb R}$. Set $h=f+g$ and $S=R(\partial h)$.
The following are equivalent:
\begin{enumerate}\upshape
\item $\partial h=\partial f+\partial g$.
\item $R(\partial f+\partial g)=S$.
\item $\operatorname{Epi}h^*\cap(S\times\mathbb R)
 \subset\operatorname{Epi}f^*+\operatorname{Epi}g^*$.
\item For every $y\in S$ there exists $v\in Y$ such that
 \[
 h^*(y)=f^*(v)+g^*(y-v).
 \]
\end{enumerate}
The epigraph condition in \textup{(3)} is equivalent to its
restriction to the lower boundary
$\{(y,h^*(y)):y\in S\}$, or to inclusion of that boundary in
$\operatorname{Graph}f^*+\operatorname{Graph}g^*$.
\end{thm}

\begin{proof}
One always has $\partial f+\partial g\subset\partial h$, so (1)
implies (2). If (2) holds, fix $y\in S$ and choose $a\in X$ and
$v\in\partial f(a)$, $y-v\in\partial g(a)$. The two Fenchel
equalities at $a$ and $y\in\partial h(a)$ give (4).

Assume (4), and take $(x,y)\in\operatorname{Graph}(\partial h)$.
Then $f(x)$ and $g(x)$ are finite, as is $h^*(y)$. The sum of
the two nonnegative Fenchel defects for $(x,v)$ and $(x,y-v)$
is $f^*(v)+g^*(y-v)+h(x)-\langle x,y\rangle=0$. Hence
$v\in\partial f(x)$ and $y-v\in\partial g(x)$, proving (1).
For $y\in S$, $h^*(y)$ is finite. If $(y,h^*(y))$ belongs to
the epigraph sum, that membership gives a decomposition with
$f^*(v)+g^*(y-v)\le h^*(y)$. The reverse inequality follows from
Fenchel--Young at any $x$ with $y\in\partial h(x)$. Conversely,
(4) expresses the lower boundary as a sum of graph points.
Adding excess height to one summand gives every point above that
boundary. This proves (3)$\Leftrightarrow$(4) and both boundary
formulations.
\end{proof}

For proper convex functions and continuous single-valued linear
maps, the corresponding range test is the criterion of
\cite[Theorems~5.1--5.2]{LiEtAl09}; see also
\cite[Corollary~5.10]{FangLiYang11}. The restriction to $S$
records exactly which linearly perturbed primal problems attain a
finite minimum. By contrast, the full epigraph equality in
Theorem~\ref{SR} tests every finite conjugate value.

\begin{thm}
\label{RgL} Let $(X,Y,\langle\cdot,\cdot\rangle)$, $(U,V,\,\prec\!\!\cdot,\cdot\!\!\succ)$
be dual systems, let $g:U\to\overline{\mathbb{R}}$, and let $L:D(L)\subset X\rightrightarrows U$
be linear. Then
\begin{equation}
\operatorname{Graph}(L^{*}\circ\partial g\circ L)=\operatorname{Graph}(\partial(g\ld L))\cap\big(A_{g}^{L}\times(A_{g^{*}}^{(L^{*})^{-1}}\cap[(g\ld L)^{*}=g^{*}\ld(L^{*})^{-1}])\big).\label{eq:-12}
\end{equation}
In particular, if $L:D(L)\subset X\to U$ is linear single-valued,
then
\begin{equation}
\operatorname{Graph}(L^{*}\circ\partial g\circ L)=\operatorname{Graph}(\partial(g\circ L))\cap\big(X\times(A_{g^{*}}^{(L^{*})^{-1}}\cap[(g\circ L)^{*}=g^{*}\ld(L^{*})^{-1}])\big).\label{eq:-15}
\end{equation}

Here $\partial(g\ld L)$, $\partial(g\circ L)$ are taken with respect
to $(X,Y,\langle\cdot,\cdot\rangle)$, $\partial g$ with respect
to $(U,V,\,\prec\!\!\!\cdot,\cdot\!\!\!\succ)$, and $L^{*}$ is the
adjoint of $L$.
\end{thm}

\begin{proof}
We use Theorem~\ref{RgN} for $N=L$ linear, in which case $N^{\star}\diamond\partial g\diamond N=L^{*}\circ\partial g\circ L$
and, whenever $L$ is single-valued, $g\ld N=g\circ L$.
\end{proof}
\begin{cor}
Let $(U,V,\,\prec\!\!\cdot,\cdot\!\!\succ)$ be a dual system and
let $g:U\to\overline{\mathbb{R}}$. Then
\begin{equation}
\partial g(0)\neq\emptyset\ \Leftrightarrow\ g(0)=g^{**}(0)\in\mathbb{R},\ \mathrm{and}\ \exists v\in V,\ g^{*}(v)=-g^{**}(0).\label{eq:-22}
\end{equation}
\end{cor}

\begin{proof}
For finite $g(0)$, the inequality $g^{**}(0)\le g(0)$ and
the identity $g^{**}(0)=\sup_{v\in V}(-g^*(v))$ give the result:
equality and attainment are exactly the finite Fenchel equality
$g(0)+g^*(v)=0$, or $v\in\partial g(0)$. If $g(0)$ is not
finite, neither side of \eqref{eq:-22} holds.
\end{proof}
\begin{thm}
\label{FDF} Let $(X,Y,\langle\cdot,\cdot\rangle)$, $(U,V,\,\prec\!\!\cdot,\cdot\!\!\succ)$
be dual systems and let $G:X\times U\to\overline{\mathbb{R}}$ and
$g(u)=\inf_{x\in X}G(x,u)$, $u\in U$. Then
\begin{equation}
\inf_{x\in X}G(x,0)\ge\sup_{v\in V}\big(-G^{*}(0,v)\big);\label{eq:-24}
\end{equation}
\begin{equation}
\inf_{x\in X}G(x,0)=\max_{v\in V}\big(-G^{*}(0,v)\big)\in\mathbb{R}\ \Leftrightarrow\ \partial g(0)\neq\emptyset;\label{eq:-25}
\end{equation}
\begin{equation}
\begin{aligned}
&\min_{z\in X}G(z,0)=\max_{w\in V}\big(-G^{*}(0,w)\big)\in\mathbb{R}\\
&\qquad\Leftrightarrow\ (0,v)\in\partial G(x,0)
   \quad\text{for some }x\in X,\ v\in V;
\end{aligned}
\label{eq:-45}
\end{equation}
in which case $\inf_{z\in X}G(z,0)=G(x,0)$ and $\inf_{w\in V}G^{*}(0,w)=G^{*}(0,v)$.

\medskip

Here $\min$/$\max$ denote an infimum/supremum that is attained when
finite and $G^{*}$, $\partial G$ are taken with respect to the dual
system $(X\times U,Y\times V,\cdot)$, where $(x,u)\cdot(y,v)=\langle x,y\rangle+\prec u,v\succ$.
\end{thm}

\begin{proof}
Write $g(u)=\inf_{x\in X}G(x,u)$. Directly from the definitions,
\[
 g^*(v)=\sup_{u\in U,\,x\in X}\{\prec u,v\succ-G(x,u)\}
 =G^*(0,v),\qquad v\in V.
\]
Thus $g(0)\ge -G^*(0,v)$ for every $v$, proving \eqref{eq:-24}.
Equality for some $v$, with a finite common value, is equivalent
to $v\in\partial g(0)$, proving \eqref{eq:-25}.

If the two extrema in \eqref{eq:-45} are finite, attained and
equal, take a primal minimizer $x$ and a dual maximizer $v$.
Then $G(x,0)+G^*(0,v)=0$, so $(0,v)\in\partial G(x,0)$.
Conversely, if $(0,v)\in\partial G(x,0)$, then the subgradient
inequality on $X\times\{0\}$ gives $g(0)=G(x,0)\in\mathbb R$.
Fenchel equality gives $G^*(0,v)=-G(x,0)$, so $v$ is a dual
maximizer by \eqref{eq:-24}.
\end{proof}
\section{Chain rules for convex-graph and nonlinear relations}
\label{sec:nonlinear-chain}

A convex process has a conic graph, so every finite graph support
value is zero. Without conicity, the support value must be kept.
We first identify the exact dual condition for this more general
chain rule. We then give two qualifications for convex graphs and
a criterion for passing from a convexified graph back to a
nonconvex one.

Let $N:X\rightrightarrows U$ have nonempty graph, let
$g:U\to(-\infty,+\infty]$ be proper, and set $\phi=g\ld N$. In the
product duality, write
\[
 \sigma_N(y,-v)
 :=\sup_{(a,b)\in\operatorname{Graph}N}
       \{\langle a,y\rangle-\prec b,v\succ\}.
\]
The (global) graph coderivative at $(x,u)\in\operatorname{Graph}N$
is defined here by
\[
 D^*N(x,u)(v)
 :=\{y\in Y\mid \sigma_N(y,-v)=\langle x,y\rangle-\prec u,v\succ\}.
\]
For a convex graph this is the usual convex graph coderivative.
For a nonconvex graph it uses global support inequalities, not a
limiting normal cone. Let
\[
 M(x):=\{u\in N(x)\mid g(u)=\phi(x)\in\mathbb R\}.
\]
For comparison, if $P(x,u):=g(u)+\iota_{\operatorname{Graph}N}(x,u)$
and $u\in M(x)$, then
\begin{equation}\label{eq:marginal-product-normal}
 y\in\partial\phi(x)\quad\Longleftrightarrow\quad
 (y,0)\in\partial P(x,u).
\end{equation}
Indeed, the subgradient inequality for $\phi$ gives that for $P$ by
comparison with any point of a competing fiber. The reverse follows
by taking the infimum in each fiber.

\begin{thm}[Chain rule at a finite fiber minimum]\label{thm:nonlinear-chain}
In the above dual systems assume that $R(N)\cap\operatorname{dom}g$
is nonempty. For $y\in Y$ define
\[
 H_y(w):=\inf_{(a,b)\in\operatorname{Graph}N}
       \{g(b+w)-\langle a,y\rangle\},\qquad w\in U.
\]
Fix $x\in A_g^N$, $u\in M(x)$, and $y\in\partial\phi(x)$. The
following are equivalent:
\begin{enumerate}\upshape\renewcommand{\labelenumi}{(\roman{enumi})}
\item $y\in D^*N(x,u)(v)$ for some $v\in\partial g(u)$;
\item $\phi^*(y)=\min_{v\in V}\{g^*(v)+\sigma_N(y,-v)\}\in\mathbb R$;
\item $\partial H_y(0)\ne\emptyset$.
\end{enumerate}
The witnesses $v$ in (i) are exactly the minimizers in (ii)
and the elements of $\partial H_y(0)$. This set is independent of
the choice of $u\in M(x)$.
\end{thm}

\begin{proof}
Directly from the definitions,
\begin{align}
 H_y(0)&=-\phi^*(y),\label{eq:nonlinear-H0}\\
 H_y^*(v)
 &=\sup_{\substack{w\in U\\(a,b)\in\operatorname{Graph}N}}
     \{\prec w,v\succ-g(b+w)+\langle a,y\rangle\}\notag\\
 &=g^*(v)+\sigma_N(y,-v).\label{eq:nonlinear-Hstar}
\end{align}
The last line follows from the substitution $s=b+w$. Neither
summand is $-\infty$. Apply Theorem~\ref{FDF} to the
perturbation
\[
 ((a,b),w)\longmapsto
 g(b+w)-\langle a,y\rangle+\iota_{\operatorname{Graph}N}(a,b).
\]
Its marginal in $w$ is $H_y$. This gives (ii)$\Leftrightarrow$(iii)
and weak duality $\phi^*(y)\le g^*(v)+\sigma_N(y,-v)$.
More precisely, the finite Fenchel equality at $(0,v)$ shows
that the minimizers in (ii) are exactly $\partial H_y(0)$.

Since $u\in M(x)$ and $y\in\partial\phi(x)$, we have
$\phi^*(y)=\langle x,y\rangle-g(u)\in\mathbb R$. Consequently,
\begin{align*}
 g^*(v)+\sigma_N(y,-v)-\phi^*(y)
 &= \big(g^*(v)+g(u)-\prec u,v\succ\big)\\
 &\quad+\big(\sigma_N(y,-v)-\langle x,y\rangle+\prec u,v\succ\big).
\end{align*}
Both terms on the right are nonnegative. The first vanishes exactly
when $v\in\partial g(u)$, and the second exactly when
$y\in D^*N(x,u)(v)$. The identity holds for each $u\in M(x)$, so
every dual minimizer works for every such $u$. Conversely, the same
two vanishing terms always imply the subgradient inequality for
$\phi$ when $u\in M(x)$: the cost and graph inequalities imply
$g(b)\ge g(u)+\langle a-x,y\rangle$ for every $(a,b)$ in the graph;
take the fiber infimum.
\end{proof}

The shift $w$ is the perturbation of the output variable. The
equivalence of dual attainment with subdifferentiability of the
perturbed value at zero is the fundamental duality argument of
\cite[Theorems~2.7.1 and~2.7.4]{Zalinescu02}. Here the computation
of the conjugate is explicit and does not require $N$ to be a
convex process.

\begin{thm}[Marginal chain rule for convex graphs]\label{thm:convex-graph-chain}
Let $g$ be proper convex and $\operatorname{Graph}N$ be convex.
Assume either of the following:
\begin{enumerate}\upshape\renewcommand{\labelenumi}{(\roman{enumi})}
\item $g$ is continuous at some $u_0\in R(N)\cap\operatorname{dom}g$
for a locally convex topology on $U$ compatible with $(U,V)$;
\item $X,U$ are Banach spaces paired with their continuous duals,
$\operatorname{Graph}N$ is norm closed, $g$ is norm lower
semicontinuous, and
\[
 \bigcup_{t>0} t\big(\operatorname{dom}g-R(N)\big)
\quad\text{is a closed linear subspace of }U.
\]
\end{enumerate}
Then for every $y\in Y$,
\begin{equation}\label{eq:-33}
 \phi^*(y)=\inf_{v\in V}\{g^*(v)+\sigma_N(y,-v)\},
\end{equation}
and the infimum is attained whenever $\phi^*(y)$ is finite.
For every $x\in A_g^N$ and every $u\in M(x)$,
\begin{equation}\label{eq:convex-graph-chain}
 \partial(g\ld N)(x)=
 \bigcup_{v\in\partial g(u)} D^*N(x,u)(v).
\end{equation}
In particular, the equality holds for each choice of a finite
fiber minimizer, not merely for some choice.
\end{thm}

\begin{proof}
In either case the graph contains a point with finite cost. For (ii),
this follows because the closed linear subspace in the assumption
contains zero. Hence $\phi^*$ never takes the value $-\infty$.
If $\phi^*(y)=+\infty$, \eqref{eq:-33} follows from weak duality.

Under (i), fix $y$ with $\phi^*(y)$ finite and take
$(x_0,u_0)\in\operatorname{Graph}N$. The function $H_y$ is convex
by joint convexity in $(a,b,w)$ and minimization over the convex
graph. It satisfies
$H_y(w)\le g(u_0+w)-\langle x_0,y\rangle$, so it is bounded above
by a finite constant on a neighborhood of zero. Its value at zero
is finite. It cannot take $-\infty$ at any $w$: otherwise take a
small negative multiple of $w$ in that neighborhood and use
convexity on the segment joining it to $w$. This would give
$H_y(0)=-\infty$. The local upper bound and finiteness at zero
imply continuity and subdifferentiability there, by the supporting
hyperplane theorem for convex functions on locally convex spaces.
Since the topology is compatible, a supporting slope belongs to
$V$. Equations \eqref{eq:nonlinear-H0}--\eqref{eq:nonlinear-Hstar}
then give \eqref{eq:-33} with attainment.

Under (ii), put $P_1(x,u)=g(u)$ and
$P_2=\iota_{\operatorname{Graph}N}$. These are proper lower
semicontinuous convex functions on the Banach product. The cone
generated by $\operatorname{dom}P_1-\operatorname{dom}P_2$ is
\[
 X\times\bigcup_{t>0}t(\operatorname{dom}g-R(N)),
\]
a closed linear subspace. The Attouch--Br\'ezis exact conjugate
sum theorem \cite{AttouchBrezis86}, applied at $(y,0)$,
gives
\begin{equation}\label{eq:-29}
 \phi^*(y)=(P_1+P_2)^*(y,0)
 =\inf_{v\in V}\{g^*(v)+\sigma_N(y,-v)\},
\end{equation}
with attainment at finite values. Here the first equality is
obtained by taking the supremum over the graph, and the second uses
$P_1^*(a,v)=\iota_{\{0\}}(a)+g^*(v)$.
Finally, \eqref{eq:convex-graph-chain} follows from
Theorem~\ref{thm:nonlinear-chain} and the converse inclusion proved
there.
\end{proof}

For convex graphs, \eqref{eq:convex-graph-chain} is the standard
coderivative formula for a marginal function; compare
\cite[Theorem~8.1]{CuongEtAl22a} for algebraic-core qualifications.
The perturbation proof also identifies exactly what changes in
the polar formula. The conic reduction below recovers the
continuous-cost case of \cite[Theorem~2.8.6]{Zalinescu02}, as well
as the closed-graph Banach case under the qualification in
Theorem~\ref{thm:convex-graph-chain}\textup{(ii)}.

\begin{thm}[Convex processes]\label{CC}
Let $C$ have a convex conic graph, and suppose that $C$ and $g$
satisfy the hypotheses of Theorem~\ref{thm:convex-graph-chain}.
Then $(g\ld C)^*=g^*\ld(C^\star)^{-1}$ and
\[
 A_{g^*}^{(C^\star)^{-1}}=[(g\ld C)^*\in\mathbb R].
\]
Moreover,
\begin{equation}\label{eq:-26}
 \operatorname{Graph}(C^\star\diamond\partial g\diamond C)
 =\operatorname{Graph}(\partial(g\ld C))\cap(A_g^C\times Y).
\end{equation}
Equivalently, for any finite fiber minimizer $u\in C(x)$,
\begin{equation}\label{eq:-28}
 y\in\partial(g\ld C)(x)
 \quad\Longleftrightarrow\quad
 \exists v\in\partial g(u):\
 y\in C^\star(v),\quad \langle x,y\rangle=\prec u,v\succ.
\end{equation}
\end{thm}

\begin{proof}
For a convex cone, $\sigma_C(y,-v)$ is zero if
$y\in C^\star(v)$ and $+\infty$ otherwise.
Thus \eqref{eq:-33} is the asserted conjugate identity, including
attainment at finite values. Theorem~\ref{gNi} now gives
\eqref{eq:-26}; \eqref{eq:-28} follows from
\eqref{eq:convex-graph-chain} and the definition of $D^*C$.
\end{proof}

\begin{thm}[The zero-level polar trace for convex graphs]\label{C}
Suppose that $C$ and $g$ satisfy the hypotheses of
Theorem~\ref{thm:convex-graph-chain}. Let $\Xi$ be the set of
$y\in Y$ for which the infimum in \eqref{eq:-33}, with $N=C$,
is finite and has a minimizer $v$ satisfying $\sigma_C(y,-v)=0$.
Then
\begin{equation}\label{eq:-30}
 A_{g^*}^{(C^\star)^{-1}}\cap[(g\ld C)^*=g^*\ld(C^\star)^{-1}]=\Xi
\end{equation}
and
\begin{equation}\label{eq:-32}
 \operatorname{Graph}(C^\star\diamond\partial g\diamond C)
 =\operatorname{Graph}(\partial(g\ld C))\cap(A_g^C\times\Xi).
\end{equation}
\end{thm}

\begin{proof}
By definition,
\begin{equation}\label{eq:-39}
 (g^*\ld(C^\star)^{-1})(y)
 =\inf\{g^*(v)\mid\sigma_C(y,-v)\le0\}.
\end{equation}
If the infimum here is attained and equals the finite value
$(g\ld C)^*(y)$, then any minimizer $v$ satisfies
\[
 (g\ld C)^*(y)\le g^*(v)+\sigma_C(y,-v)
 \le g^*(v)=(g\ld C)^*(y).
\]
Consequently $v$ also minimizes in \eqref{eq:-33} and its support
value is zero. Conversely, a finite minimizer in \eqref{eq:-33}
with zero support is feasible in \eqref{eq:-39}. Weak duality forces
equality and attainment in \eqref{eq:-39}. This proves
\eqref{eq:-30}, and \eqref{eq:-32} is then \eqref{eq:-44}.
\end{proof}

\begin{rem}[An affine graph need not give a zero-level contact]
\label{ex:affine-polar-trace}
In the usual real pairing, let $C(x)=\{x+1\}$ and $g(u)=u$.
The marginal is $x+1$ and its subdifferential is $\{1\}$ at every
$x$. The cost slope is $v=1$ and $(1,-1)$ is a normal to the graph
at every $(x,x+1)$, with support value $-1$. Although
$1\in C^\star(1)$, the contact equality $x=x+1$ is impossible.
Hence $C^\star\diamond\partial g\diamond C$ is empty, whereas
\eqref{eq:convex-graph-chain} gives the full subdifferential.
\end{rem}

\begin{thm}[Transfer from a convexified graph]\label{thm:nonconvex-transfer}
Let $N$ be an arbitrary nonempty relation and let
$\operatorname{Graph}Q=\operatorname{conv}\operatorname{Graph}N$.
Suppose $Q$ and $g$ satisfy the hypotheses of
Theorem~\ref{thm:convex-graph-chain}, and put
$\phi_Q=g\ld Q$. Fix $x\in A_g^N$, $u\in M(x)$, and
$y\in\partial\phi(x)$. The following are equivalent:
\begin{enumerate}\upshape\renewcommand{\labelenumi}{(\roman{enumi})}
\item $y\in D^*N(x,u)(v)$ for some $v\in\partial g(u)$;
\item $\phi^*(y)=\phi_Q^*(y)$;
\item $\phi_Q(x)=\phi(x)$ and $y\in\partial\phi_Q(x)$.
\end{enumerate}
Consequently, for each $x\in A_g^N$ and each $u\in M(x)$,
\begin{equation}\label{eq:nonconvex-represented}
 \bigcup_{v\in\partial g(u)}D^*N(x,u)(v)=
 \begin{cases}
 \partial\phi_Q(x),&\phi_Q(x)=\phi(x),\\
 \varnothing,&\phi_Q(x)<\phi(x).
 \end{cases}
\end{equation}
In particular, if $\phi_Q=\phi$, then
\eqref{eq:convex-graph-chain} holds for $N$ at every point
of $A_g^N$ and for every finite fiber minimizer there.
If $\operatorname{Graph}N$ is a cone, the graph-support
representation in \eqref{eq:nonconvex-represented} is
the zero-level polar representation. Thus if both
$\phi_Q=\phi$ and $\operatorname{Graph}N$ is a cone,
\eqref{eq:-26} holds with $N$ in place of $C$.
\end{thm}

\begin{proof}
Taking a convex hull does not change the support function.
Theorem~\ref{thm:convex-graph-chain} identifies the right-hand
side of \eqref{eq:-33} for $Q$ with $\phi_Q^*(y)$, with attainment
at finite values. Hence Theorem~\ref{thm:nonlinear-chain} gives
(i) $\Leftrightarrow$ (ii). Also,
\[
 \phi_Q^*(y)\ge\langle x,y\rangle-\phi_Q(x)
 \ge\langle x,y\rangle-\phi(x)=\phi^*(y).
\]
Equality of the ends forces $\phi_Q(x)=\phi(x)$ and equality in
the Fenchel inequality for $\phi_Q$ at $(x,y)$, which is (iii).
Conversely, (iii) gives equality of the ends. To obtain
\eqref{eq:nonconvex-represented}, recall that any represented
slope belongs to $\partial\phi(x)$ by the graph and cost
subgradient inequalities. At a point where $\phi_Q(x)=\phi(x)$,
$\phi_Q\le\phi$ gives $\partial\phi_Q(x)\subset\partial\phi(x)$.
These observations and (i)$\Leftrightarrow$(iii) prove the two
cases. The last assertion uses that a nonempty cone has only
zero or infinite support values.
\end{proof}

\begin{rem}[Only some slopes are represented at one attained fiber]
\label{ex:nonconvex-partial-slopes}
Use the usual pairings on $X=\mathbb R$ and $U=\mathbb R^2$ and
set
\[
 N(x)=\{(x,-1),(x,1)\},\qquad
 g(s,t)=\max\{0,s,-s+|t|-1\}.
\]
The cost is finite, continuous and convex. The graph of $N$
is not convex, and its convex hull is the graph of
$Q(x)=\{x\}\times[-1,1]$. On the original fiber the two
outputs have cost $\max\{0,x,-x\}=|x|$. On the relaxed fiber
$t=0$ minimizes the cost, so
\[
 \phi(x)=|x|,\qquad \phi_Q(x)=\max\{0,x,-x-1\}.
\]
In particular, $\phi_Q(0)=\phi(0)=0$, and both original fiber
values attain the minimum there. But $\partial\phi(0)=[-1,1]$
and $\partial\phi_Q(0)=[0,1]$, since $\phi_Q$ agrees with
$x\mapsto\max\{0,x\}$ on a neighborhood of zero. Hence
\eqref{eq:nonconvex-represented} gives exactly the slopes
in $[0,1]$ at either of the original minimizing outputs. For
the other slopes in $[-1,0)$ the relaxed conjugate is strictly
larger: $\phi^*(y)=0$ and $\phi_Q^*(y)=-y$ there, as is seen
by maximizing the relaxed conjugate objective at $x=-1$.
Thus convexification can lose some but not all slopes at a
single attained fiber.
\end{rem}

\begin{rem}[Two single-valued nonlinear examples]\label{ex:nonlinear-chain}
Use the usual real pairing and let $g(u)=u$. For the single-valued
relation $N(x)=\{x^2\}$ the convex hull of the graph is
$\{(x,u)\mid u\ge x^2\}$. Indeed, $u\ge x^2$ is obtained as the
average of the ordinates over $x\pm\sqrt{u-x^2}$; convexity gives
the converse inclusion. The marginal is unchanged. Moreover,
\[
 g^*=\iota_{\{1\}},\qquad
 \sigma_N(y,-1)=\sup_{a\in\mathbb R}(ay-a^2)=y^2/4.
\]
The full chain rule gives $D^*N(x,x^2)(1)=\{2x\}$, while the
zero-level polar trace represents only $(0,0)$. Thus a nonzero
support value is essential even for a smooth nonlinear map.

In contrast, for $N(x)=\{|x|\}$ the graph is a nonconvex cone and
its convex hull is the epigraph of $|\cdot|$. For $u\ge |x|$,
use the midpoint of the graph points at $x-u$ and $x+u$.
Again the marginal is unchanged. Here $N^\star(1)=[-1,1]$ and
the contact condition is $xy=|x|$. The polar chain rule is exact
at every $x$, including $x=0$, despite the nonconvex graph.
\end{rem}

\begin{rem}[Convexity of the marginal alone is not enough]
\label{ex:nonlinear-chain-gap}
Take $N(x)=\{-1,1\}$ for all $x\in\mathbb R$ and $g(u)=u^2$.
The marginal is the constant $1$ with subdifferential $\{0\}$,
and both fiber values attain the minimum. But $Q(x)=[-1,1]$ gives
$\phi_Q=0$, so $\phi^*(0)=-1<0=\phi_Q^*(0)$. At $u=\pm1$ the
only cost slope is $2u$, whereas a graph support at $u$ with
$y=0$ requires $(b-u)2u\ge0$ for every $b\in\{-1,1\}$, which
fails at $b=-u$. Thus even finite primal attainment and a finite
continuous convex marginal do not give the nonlinear chain rule
without the dual condition.
\end{rem}

\begin{rem}[A convex graph with no dual minimizer]
\label{ex:nonlinear-chain-no-multiplier}
Let $N(x)=[x^2,+\infty)$ and $g=\iota_{(-\infty,0]}$ in the
usual real pairing. Then $\phi=\iota_{\{0\}}$, the fiber minimum
at $x=0$ is attained at $u=0$, and $\partial\phi(0)=\mathbb R$.
Neither qualification in Theorem~\ref{thm:convex-graph-chain}
holds: $g$ is not continuous at $0$ and the cone generated by
$\operatorname{dom}g-R(N)$ is $(-\infty,0]$.
For $v>0$, $g^*(v)=0$ and $\sigma_N(y,-v)=y^2/(4v)$.
For $v<0$, $g^*(v)=+\infty$, while for $v=0$ the support value
is $+\infty$ if $y\ne0$. Thus for $y\ne0$ the dual infimum
equals $\phi^*(y)=0$ but is not attained. Theorem~\ref{thm:nonlinear-chain}
shows that the coderivative formula misses every nonzero slope.
This failure is due to nonattainment rather than a numerical
duality gap. More precisely, for $y\ne0$ and $\varepsilon>0$,
the dual objective is at most $\phi^*(y)+\varepsilon$ exactly
when $v\ge y^2/(4\varepsilon)$.
\end{rem}

\section{Sum rule revisited}

Let $(X,Y,\langle\cdot,\cdot\rangle)$ be a dual system and let
$f,g:X\to\overline{\mathbb R}$. Put $\phi=f+g$ and define the
infimal convolution $\psi=f^*\Square g^*$ and its finite
attainment set by
\[
 \psi(y)=\inf_{v\in Y}\{f^*(v)+g^*(y-v)\},\qquad y\in Y,
\]
\begin{equation}\label{eq:-50}
 \operatorname{A}_{\Square}(f^*,g^*)
 :=\{y\in Y\mid
 \exists v\in Y,\ \psi(y)=f^*(v)+g^*(y-v)\in\mathbb R\}.
\end{equation}
Weak duality $\phi^*\le\psi$ holds with the extended-real
convention in Section~\ref{2}. To see this, fix $y,v\in Y$.
At every $x$ where $f(x)$ and $g(x)$ are finite, sum the two
Fenchel inequalities. Points where $\phi(x)=+\infty$ do not
increase the supremum defining $\phi^*(y)$. If $\phi(x)=-\infty$
at some $x$, then at least one of $f(x),g(x)$ is $-\infty$ and
neither is $+\infty$, so $f^*(v)+g^*(y-v)=+\infty$.

\begin{equation}
y\in\operatorname{A}_{\Square}(f^{*},g^{*})\ \Leftrightarrow\ \arg\min\{f^{*}(\cdot)+g^{*}(y-\cdot)\}\neq\emptyset\ \Leftrightarrow\ 0\in R\big(\partial(f^{*}(\cdot)+g^{*}(y-\cdot))\big),\label{eq:-55}
\end{equation}
The direct graph and range identities are
\begin{equation}
\operatorname{Graph}(\partial f+\partial g)=\operatorname{Graph}(\partial(f+g))\cap\big(X\times(\operatorname{A}_{\Square}(f^{*},g^{*})\cap[(f+g)^{*}=f^{*}\Square g^{*}])\big),\label{eq:-47}
\end{equation}
\begin{equation}
R(\partial f+\partial g)=R(\partial(f+g))\cap\operatorname{A}_{\Square}(f^{*},g^{*})\cap[(f+g)^{*}=f^{*}\Square g^{*}],\label{eq:-48}
\end{equation}
Indeed, if $v\in\partial f(x)$ and $y-v\in\partial g(x)$, then
$y\in\partial\phi(x)$. The two Fenchel equalities give
$f^*(v)+g^*(y-v)=\langle x,y\rangle-\phi(x)=\phi^*(y)$.
Weak duality then gives $\psi(y)=\phi^*(y)$ with finite
attainment. Conversely, suppose that $y\in\partial\phi(x)$,
$\psi(y)=\phi^*(y)$, and $v$ attains $\psi(y)$ finitely.
Both $f(x)$ and $g(x)$ are finite, and the two nonnegative
Fenchel defects sum to
\[
 f^*(v)+g^*(y-v)+\phi(x)-\langle x,y\rangle=0.
\]
Thus $v\in\partial f(x)$ and $y-v\in\partial g(x)$. This
proves \eqref{eq:-47}, and projection onto $Y$ gives
\eqref{eq:-48}. In particular, as in Theorem~\ref{f+g},
\begin{equation}
\begin{aligned}\partial(f+g)=\partial f+\partial g & \Leftrightarrow\ R(\partial(f+g))\subset(=)R(\partial f+\partial g)\\
\Leftrightarrow\ R(\partial(f+g)) & \subset\operatorname{A}_{\Square}(f^{*},g^{*})\cap[(f+g)^{*}=f^{*}\Square g^{*}]\\
\Leftrightarrow\ \forall y\in R(\partial(f+g)), & \ \exists v\in Y:\ (f+g)^{*}(y)=f^{*}(v)+g^{*}(y-v).
\end{aligned}
\label{eq:-49}
\end{equation}

Additionally
\begin{equation}
\begin{aligned}
&\operatorname{Epi}(\phi^*)\cap
 \big((\operatorname{A}_{\Square}(f^*,g^*)\cap[\phi^*=\psi])\times\mathbb R\big)\\
&\qquad\subset\operatorname{Epi}(f^*)+\operatorname{Epi}(g^*)
 \subset\operatorname{Epi}(\phi^*).
\end{aligned}
\label{eq:-31}
\end{equation}
Indeed, the second inclusion in (\ref{eq:-31}) follows directly from
$(f+g)^{*}\le f^{*}\Square g^{*}$. For the first inclusion let $(y,t)\in\operatorname{Epi}((f+g)^{*})\cap\big((\operatorname{A}_{\Square}(f^{*},g^{*})\cap[\phi^{*}=\psi])\times\mathbb{R}\big)$,
i.e., $y\in\operatorname{A}_{\Square}(f^{*},g^{*})\cap[\phi^{*}=\psi]$
and $(f+g)^{*}(y)\le t$. From $y\in\operatorname{A}_{\Square}(f^{*},g^{*})\cap[\phi^{*}=\psi]$,
for some $v\in Y$, $\mathbb{R}\ni f^{*}(v)+g^{*}(y-v)=(f^{*}\Square g^{*})(y)=(f+g)^{*}(y)\le t$
from which $f^{*}(v)\in\mathbb{R}$, and so
\[
(y,t)=(v,f^{*}(v))+(y-v,t-f^{*}(v))\in\operatorname{Epi}(f^{*})+\operatorname{Epi}(g^{*}).
\]

The following result is known in a slightly restricted context (see
e.g. \cite[Proposition 2.2, Theorem 3.2]{BotWanka06}).
\begin{thm}
\label{SR} Let $(X,Y,\langle\cdot,\cdot\rangle)$ be a dual system
and let $f,g:X\to\overline{\mathbb{R}}$ be such that $\operatorname{dom}f\cap\operatorname{dom}g\neq\emptyset$.
The following are equivalent

\medskip{}

\begin{uprightsubpoints}
(i) $[(f+g)^{*}\in\mathbb{R}]=\operatorname{A}_{\Square}(f^{*},g^{*})$
and $(f+g)^{*}=f^{*}\Square g^{*}$.

\medskip{}

(ii) $\operatorname{Epi}(f^{*})+\operatorname{Epi}(g^{*})=\operatorname{Epi}((f+g)^{*})$.
\end{uprightsubpoints}

\medskip{}

In this case $\partial(f+g)=\partial f+\partial g$.
\end{thm}

\begin{proof}
Since $f$ and $g$ have a common domain point, $(f+g)^*$ never takes
the value $-\infty$.

(i) $\Rightarrow$ (ii) If $[(f+g)^{*}\in\mathbb{R}]\subset\operatorname{A}_{\Square}(f^{*},g^{*})$
and $(f+g)^{*}=f^{*}\Square g^{*}$, then, because $\operatorname{Epi}((f+g)^{*})\subset[(f+g)^{*}\in\mathbb{R}]\times\mathbb{R}$
(\ref{eq:-31}) becomes (ii).

(ii) $\Rightarrow$ (i) Recall that, in general $(f+g)^{*}\le f^{*}\Square g^{*}$.
Take an arbitrary $y\in Y$. If $(f+g)^{*}(y)=+\infty$ then $(f+g)^{*}(y)=(f^{*}\Square g^{*})(y)=+\infty$.

If $(f+g)^{*}(y)\in\mathbb{R}$ then $(y,(f+g)^{*}(y))\in\operatorname{Epi}((f+g)^{*})=\operatorname{Epi}(f^{*})+\operatorname{Epi}(g^{*})$,
so, there exist $(v,t)\in\operatorname{Epi}(f^{*})$ such that $(y-v,(f+g)^{*}(y)-t)\in\operatorname{Epi}(g^{*})$,
that is, $g^{*}(y-v)\le(f+g)^{*}(y)-t$. Therefore
\[
(f^{*}\Square g^{*})(y)\le f^{*}(v)+g^{*}(y-v)\le(f+g)^{*}(y)\le(f^{*}\Square g^{*})(y),
\]
from which $y\in\operatorname{A}_{\Square}(f^{*},g^{*})\cap[(f+g)^{*}=f^{*}\Square g^{*}]$.

In this case $\partial(f+g)=\partial f+\partial g$, since by (\ref{eq:-49}),
$R(\partial(f+g))\subset[(f+g)^{*}\in\mathbb{R}]\subset\operatorname{A}_{\Square}(f^{*},g^{*})\cap[(f+g)^{*}=f^{*}\Square g^{*}]$.
\end{proof}
Several standard constraint qualifications imply the hypotheses of
Theorem~\ref{SR}; see, for example, \cite[Theorem~2.8.7]{Zalinescu02}
and \cite[Theorem~3.2]{BotWanka06}. These hypotheses, however, are
not necessary for the subdifferential sum rule, even for proper
lower semicontinuous convex functions in finite dimensions.

\begin{rem}[An exact sum rule with a conjugate gap]
\label{ex:sum-rule-duality-gap}
In $\mathbb R^2$ with the Euclidean pairing, put
$L_0=\mathbb R\times\{0\}$ and define
\[
 \begin{aligned}
 k(a)&=
 \begin{cases}
 a\log a-a,&a>0,\\
 0,&a=0,\\
 +\infty,&a<0,
 \end{cases}\\[4pt]
 \varphi(a,b)&=
 \begin{cases}
 k(a)+\max\{0,1-\sqrt{ab}\},&a,b\ge0,\\
 +\infty,&\text{otherwise}.
 \end{cases}
 \end{aligned}
\]
Set $f=\varphi^*$ and $g=\iota_{L_0}$. The geometric mean is concave
on $\mathbb R_+^2$, so $\varphi$ is proper, lower semicontinuous,
and convex. Thus $f$ is proper lower semicontinuous convex and
$f^*=\varphi$ by Fenchel--Moreau. The function $g$ is also proper
lower semicontinuous convex.

If $a>0$, the infimum of $\varphi(a,b)$ over $b\in\mathbb R$
is $k(a)$, attained precisely when $b\ge 1/a$. At $a=0$ that
infimum is $1$. It follows that
\[
 f(t,0)=\sup_{a\ge0}\left\{ta-\inf_{b\in\mathbb R}\varphi(a,b)\right\}
 =e^t \qquad(t\in\mathbb R).
\]
Indeed, the supremum over $a>0$ is attained uniquely at $a=e^t$
and has value $e^t$, while the term at $a=0$ is $-1$.
Fenchel--Young equality therefore gives
\[
 \partial f(t,0)=\{(e^t,b)\mid b\ge e^{-t}\}.
\]
On the other hand, $\partial g(t,0)=\{0\}\times\mathbb R$.
Since $(f+g)(t,0)=e^t$ and $f+g=+\infty$ off $L_0$, we have
\[
 (\partial f+\partial g)(t,0)
 =\{e^t\}\times\mathbb R=\partial(f+g)(t,0)
 \qquad(t\in\mathbb R).
\]
Off $L_0$, both sides are empty. Thus the sum rule holds globally
and is non-vacuous at every point of the common domain.

However, $g^*=\iota_{\{0\}\times\mathbb R}$, so for every
$\beta\in\mathbb R$,
\[
 (f^*\Square g^*)(0,\beta)=\inf_{b\in\mathbb R}\varphi(0,b)=1,
 \qquad
 (f+g)^*(0,\beta)=\sup_{t\in\mathbb R}(-e^t)=0.
\]
In particular, neither condition of Theorem~\ref{SR} holds.
The infimal convolution is even attained at every point of its
effective domain. The gap occurs on
$\{0\}\times\mathbb R=\operatorname{dom}(f+g)^*\setminus R(\partial(f+g))$,
where \eqref{eq:-49} imposes no condition.
\end{rem}

\begin{thm}
\label{SIC} Let $(X,Y,\langle\cdot,\cdot\rangle)$ be a dual system.

\begin{uprightsubpoints}
A. For every $\psi:Y\to\overline{\mathbb{R}}$, $\partial\psi=\partial\psi^{**}|_{D(\partial\psi)}$
and
\begin{equation}
\partial\psi=\partial\psi^{**}\ \Leftrightarrow\ D(\partial\psi)=D(\partial\psi^{**}).\label{eq:-51}
\end{equation}

B. Let $f,g:X\to\overline{\mathbb{R}}$ be proper convex $\sigma(X,Y)-$lower
semicontinuous with $\operatorname{dom}f\cap\operatorname{dom}g\neq\emptyset$.
The following are equivalent

\medskip

(i) $\partial(f+g)=\partial f+\partial g$.

\medskip

(ii) $D(\partial(f^{*}\Square g^{*}))=R(\partial(f+g))\subset\operatorname{A}_{\Square}(f^{*},g^{*})$.

\medskip

In this case $\partial(f^{*}\Square g^{*})=\partial(f+g)^{*}$ is
given by
\begin{equation}
\begin{aligned}(y,x)\in\operatorname{Graph}(\partial(f^{*}\Square g^{*}))\  & \Leftrightarrow\ \exists v\in\partial f(x),\ y-v\in\partial g(x)\\
 & \Leftrightarrow\ \exists v\in Y,\ x\in\partial f^{*}(v)\cap\partial g^{*}(y-v),
\end{aligned}
\label{eq:-52}
\end{equation}
\begin{equation}
y\in D(\partial(f^{*}\Square g^{*}))\ \Leftrightarrow\ \exists v\in\arg\min\{f^{*}(\cdot)+g^{*}(y-\cdot)\},\ \partial f^{*}(v)\cap\partial g^{*}(y-v)\not=\emptyset,\label{eq:-54}
\end{equation}
and
\begin{equation}
\begin{aligned}\operatorname{A}_{\Square}(f^{*},g^{*})\smallsetminus R(\partial(f+g))=\big\{ y\in\operatorname{A}_{\Square}(f^{*},g^{*})\mid\\
\forall v\in\arg\min\{f^{*}(\cdot)+g^{*}(y-\cdot)\},\  & \partial f^{*}(v)\cap\partial g^{*}(y-v)=\emptyset\big\},
\end{aligned}
\label{eq:-53}
\end{equation}
where $\operatorname{A}_{\Square}(f^{*},g^{*})$ is given in (\ref{eq:-50}).
\end{uprightsubpoints}
\end{thm}

\begin{proof}
A. If $x\in\partial\psi(y)$, the continuous affine function
$z\mapsto\psi(y)+\langle x,z-y\rangle$ is a minorant of $\psi$
and equals $\psi$ at $y$. It is therefore a minorant of
$\psi^{**}$, so $\psi^{**}(y)=\psi(y)$ and $x\in\partial\psi^{**}(y)$.
Conversely, if $y\in D(\partial\psi)$ and
$x\in\partial\psi^{**}(y)$, then $\psi^{**}(y)=\psi(y)$ by the
preceding argument. Since $\psi^{**}\le\psi$, the subgradient
inequality for $\psi^{**}$ is also valid for $\psi$ at $y$.
This proves the restriction identity and \eqref{eq:-51}.

B. Since $f$, $g$, $f+g$ are proper convex $\sigma(X,Y)-$lower
semicontinuous, $\phi=f+g$ and $\psi=f^{*}\Square g^{*}$ satisfy
$\psi^{*}=\phi$ and $\phi^{*}=\psi^{**}\le\psi$.

By (\ref{eq:-51}) $D(\partial(f^{*}\Square g^{*}))=R(\partial(f+g))$
is equivalent to $\partial(f^{*}\Square g^{*})=\partial(f+g)^{*}$.

(i) $\Rightarrow$ (ii). By \eqref{eq:-49}, $\psi=\phi^*$ on
$R(\partial\phi)$ and the infimal convolution is attained there.
If $y\in R(\partial\phi)=D(\partial\phi^*)$, then
$\psi\ge\phi^*$ and equality at $y$ give
$\partial\phi^*(y)\subset\partial\psi(y)$. Part~A gives
the reverse domain inclusion, proving (ii).

(ii) $\Rightarrow$ (i). By part~A, $\psi(y)=\psi^{**}(y)=\phi^*(y)$
on $D(\partial\psi)$. Thus every $y\in R(\partial\phi)$ has the
required dual exactness and attainment. Apply \eqref{eq:-49}.

Assume that $\partial(f+g)=\partial f+\partial g$. We obtain (\ref{eq:-52}),
since $\partial(f^{*}\Square g^{*})=\partial(f+g)^{*}=\big(\partial(f+g)\big)^{-1}$.

To verify \eqref{eq:-54}, a decomposition from \eqref{eq:-52}
attains the infimal convolution by Fenchel--Young equality.
Conversely, if an attaining decomposition has a common
subgradient $x\in\partial f^*(v)\cap\partial g^*(y-v)$, then
\eqref{eq:-52} gives $x\in\partial(f^*\Square g^*)(y)$.

Note that $y\in\operatorname{A}_{\Square}(f^{*},g^{*})\smallsetminus R(\partial(f+g))$
iff $y\in\operatorname{A}_{\Square}(f^{*},g^{*})$ and $\partial\psi(y)=\emptyset$.
From (\ref{eq:-54}) we infer (\ref{eq:-53}).
\end{proof}
\appendix

\section{Calculus rules under continuity assumptions}
\label{sec:continuity-calculus}

The aim of this appendix is to prove the continuity-based
duality and sum rules directly on the given topological vector
spaces, without assuming that they are Hausdorff or locally
convex. This is consistent with the use of nonseparated
dualities in the main text. The formulas are classical: see
\cite[Theorem~2.7.1 and Corollary~2.8.5]{Zalinescu02}.
For a locally convex formulation that does not require
Hausdorffness, see \cite[Theorem~2.7 and Corollary~3.2]{Simons13}.
We first show how local upper boundedness supplies the
continuity and the continuous subgradient needed in the
duality proof.
\begin{prop}
\label{cfc} Let $(X,\tau)$ be a topological vector space and let
$f:X\to\overline{\mathbb{R}}$ be proper convex. The following are
equivalent.

\medskip

\begin{uprightsubpoints}
(i) There exist $x_{0}\in\operatorname*{dom}f$, $V\in\mathscr{V}_{\tau}(x_{0})$,
$m\in\mathbb{R}$ such that, for every $x\in V$, $f(x)\le m$.

\medskip

(ii) There exist $x_{0}\in\operatorname*{dom}f$ such that
$f$ is $\tau-$continuous at $x_{0}$.

\medskip

(iii) $f$ is $\tau-$continuous on $\operatorname*{int}_{\tau}\operatorname*{dom}f\neq\emptyset$.

\medskip

(iv) $\operatorname*{int}_{\tau\times\tau_{0}}\operatorname*{Epi}f\neq\emptyset$,
where $\tau_{0}$ is the usual topology of $\mathbb{R}$.
\end{uprightsubpoints}

\medskip

In this case $\operatorname*{int}_{\tau}\operatorname*{dom}f\subset D(\partial f)$
where the subdifferential ``$\partial$'' is taken with respect
to the canonical duality $((X,\tau),(X,\tau)^{*},\langle\cdot,\cdot\rangle)$,
$\langle x,x^{*}\rangle\coloneqq x^{*}(x)$, where $(X,\tau)^{*}$
is the topological dual of \textup{$(X,\tau)$}.

Here $\mathscr{V}_{\tau}(x_{0})$ is the $\tau-$local base at $x_{0}$
and $\operatorname*{int}_{\tau}$ denotes the $\tau-$interior of
subsets in $X$.
\end{prop}

\begin{proof}
The implications (iii) $\Rightarrow$ (ii) $\Rightarrow$ (i) are
plain.

(i) $\Rightarrow$ (iii) We show first that $f$ is bounded above
on a neighborhood of every point in its domain interior. For every
$\overline{x}\in\operatorname*{int}_{\tau}\operatorname*{dom}f$ there
is $U\in\mathscr{V}_{\tau}(\overline{x})$ such that $U\subset\operatorname*{dom}f$
and, since $U-\overline{x}$ is absorbing, there is $t>0$ such that
$\overline{u}:=\overline{x}+t(\overline{x}-x_{0})\in U\subset\operatorname*{dom}f$.

Let $s=(1+t)^{-1}\in(0,1)$. For every $x\in V$
\[
f(s\overline{u}+(1-s)x)\le sf(\overline{u})+(1-s)f(x)\le sf(\overline{u})+(1-s)m=:m_{1}\in\mathbb{R}.
\]

Notice that $s\overline{u}+(1-s)x_{0}=\overline{x}$, $W:=s\overline{u}+(1-s)V\in\mathscr{V}_{\tau}(\overline{x})$,
and, for every $x\in W$, $f(x)\le m_{1}$.

We are ready to prove that $f$ is continuous at $\overline{x}$ or,
equivalently, that $g$ is continuous at $0$, where $g(x):=f(x+\overline{x})-f(\overline{x})$,
$x\in X$. We have $g\in\Lambda(X)$, $g(0)=0$, and
\begin{equation}
\forall x\in\overline{V}:=W-\overline{x}\in\mathscr{V}_{\tau}(0),\ g(x)\le m_{1}-f(\overline{x})=:m_{2}.\label{eq:-78}
\end{equation}
We may assume without loss of generality that $\overline{V}$ is symmetric,
i.e., $\overline{V}=-\overline{V}$; otherwise we replace $\overline{V}$
with $\overline{V}\cap-\overline{V}$. For every $\epsilon\in(0,1)$,
$x\in\epsilon\overline{V}$
\[
g(x)=g(\epsilon(\epsilon^{-1}x)+(1-\epsilon)0)\le\epsilon g(\epsilon^{-1}x)\le\epsilon m_{2},
\]
and since $-x\in\epsilon\overline{V}$
\[
0=g(0)\le\tfrac{1}{2}(g(x)+g(-x))\ \Rightarrow\ -g(x)\le g(-x)\le\epsilon m_{2}.
\]
We proved
\[
\forall\epsilon\in(0,1),\ \forall x\in\epsilon\overline{V},\ |g(x)|\le\epsilon m_{2},
\]
and that suffices for $g$ to be continuous at $0$.

(i) $\Rightarrow$ (iv) Note that $(x_{0},m+1)\in\operatorname*{int}_{\tau\times\tau_{0}}\operatorname*{Epi}f$
because $V\times(m,+\infty)\subset\operatorname*{Epi}f$ and $V\times(m,+\infty)\in\mathscr{V}_{\tau\times\tau_{0}}(x_{0},m+1)$.

(iv) $\Rightarrow$ (i) If $(x_{0},\lambda)\in\operatorname*{int}_{\tau\times\tau_{0}}\operatorname*{Epi}f$
then $V\times(\lambda-\epsilon,\lambda+\epsilon)\subset\operatorname*{Epi}f$
for some $V\in\mathscr{V}_{\tau}(x_{0})$, $\epsilon>0$; whence,
for every $x\in V$, $f(x)\le\lambda+\epsilon$.

\medskip

In this case assume that $f$ is continuous at $x_{0}\in\operatorname*{int}_{\tau}\operatorname*{dom}f$.
Note that $(x_{0},f(x_{0}))\not\in\operatorname*{int}_{\tau\times\tau_{0}}\operatorname*{Epi}f$
because, for every $\epsilon>0$, $(x_{0},f(x_{0})-\epsilon)\not\in\operatorname*{Epi}f$.
The open-convex-set form of Hahn--Banach separation applies
without a Hausdorff or local convexity assumption. Indeed,
after translating the open convex set by one of its points,
its gauge is a continuous sublinear functional. At the
translated exterior point the gauge is at least $1$, whereas
it is less than $1$ on the translated open set. A linear
functional dominated by the gauge and agreeing with it at
the exterior point is continuous. Reversing its sign
gives a separator
$p\in(X\times\mathbb{R},\tau\times\tau_{0})^{*}$ such that
\begin{equation}
\forall(x,t)\in\operatorname*{int}\!\,_{\tau\times\tau_{0}}\operatorname*{Epi}f,\ p(x,t)>p(x_{0},f(x_{0})).\label{eq:-80}
\end{equation}
Since $p(x,t)=p(x,0)+p(0,t)$, $p(\cdot,0)\in(X,\tau)^{*}$, $p(0,\cdot)\in(\mathbb{R},\tau_{0})^{*}=\mathbb{R}$
we find that $p(x,t)=\langle x,x^{*}\rangle+\alpha t$, $(x,t)\in X\times\mathbb{R}$,
for some $x^{*}\in(X,\tau)^{*}$, $\alpha\in\mathbb{R}$ and (\ref{eq:-80})
becomes
\begin{equation}
\forall(x,t)\in\operatorname*{int}\,\!_{\tau\times\tau_{0}}\operatorname*{Epi}f,\ \langle x,x^{*}\rangle+\alpha t>\langle x_{0},x^{*}\rangle+\alpha f(x_{0}).\label{eq:-79}
\end{equation}
We know that $\alpha\ge0$ because otherwise, after we let $t\to+\infty$
in (\ref{eq:-79}), we obtain a contradiction. Since $(x_{0},m+1)\in\operatorname*{int}_{\tau\times\tau_0}\operatorname*{Epi}f$,
where $m\in\mathbb{R}$, $V\in\mathscr{V}_{\tau}(x_{0})$ are such
that, for every $x\in V$, $f(x)\le m$, we know from (\ref{eq:-79})
used for $(x_{0},m+1)$ that $\alpha\neq0$.

Hence $\alpha>0$. We can assume that $\alpha=1$ otherwise we divide
(\ref{eq:-79}) by $\alpha$ and replace $x^{*}$ with $\alpha^{-1}x^{*}$.
Since $\operatorname*{cl}\,\!_{\tau\times\tau_{0}}(\operatorname*{int}\,\!_{\tau\times\tau_{0}}\operatorname{Epi}f)=\operatorname*{cl}\,\!_{\tau\times\tau_{0}}\operatorname*{Epi}f$,
the inequality in (\ref{eq:-79}) extends to
\begin{equation}
\forall(x,t)\in\operatorname*{Epi}f,\ \langle x,x^{*}\rangle+t\ge\langle x_{0},x^{*}\rangle+f(x_{0}).\label{eq:-81}
\end{equation}

From (\ref{eq:-81}) one gets for $x\in\operatorname*{dom}f$, $t=f(x)$
that
\[
\forall x\in\operatorname*{dom}f,\ \langle x-x_{0},-x^{*}\rangle+f(x_{0})\le f(x),
\]
i.e., $-x^{*}\in\partial f(x_{0})$ and so $x_{0}\in D(\partial f)$.
We proved $\operatorname*{int}_{\tau}\operatorname*{dom}f\subset D(\partial f)$.
\end{proof}
\begin{thm}
\label{FDFC} Let $(X,\tau_{X})$, $(Y,\tau_{Y})$ be topological
vector spaces and let $\Phi\in\Lambda(X\times Y)$. Assume that there
exists $x_{0}\in X$ such that $(x_{0},0)\in\operatorname{dom}\Phi$
and $\Phi(x_{0},\cdot)$ is $\tau_{Y}-$continuous at $0$. Then
\begin{equation}
\inf_{x\in X}\Phi(x,0)=\max_{y^{*}\in Y^{*}}(-\Phi^{*}(0,y^{*})).\label{eq:-138}
\end{equation}
Here $Y^{*}$ denotes the topological dual of $(Y,\tau_{Y})$ and
``$\max$'' stands for a supremum which is attained when finite.
\end{thm}

\begin{proof}
Let $h:Y\to\overline{\mathbb{R}}$, $h(y)=\inf_{x\in X}\Phi(x,y)$.
Then $h(0)\le\Phi(x_{0},0)<+\infty$ and, by a direct computation,
$h^{*}(y^{*})=\Phi^{*}(0,y^{*})$, $y^{*}\in Y^{*}$. Since $\Phi(x_{0},\cdot)$
is $\tau_{Y}-$continuous at $0$, $\Phi(x_{0},\cdot)$ is bounded
above on a $\tau_{Y}-$neighborhood $V$ of $0\in Y$. Therefore $h$
is bounded above on $V$ because $h(y)\le\Phi(x_{0},y)$, $y\in Y$.

We claim that $h$ is convex, that is,
\begin{equation}
\forall y_{1},y_{2}\in Y,\ \forall\lambda\in(0,1),\ h(\lambda y_{1}+(1-\lambda)y_{2})\le\lambda h(y_{1})+(1-\lambda)h(y_{2}).\label{eq:-139}
\end{equation}
It suffices to show (\ref{eq:-139}) when $h(y_{1}),h(y_{2})<+\infty$.
Indeed, take $t_{1},t_{2}\in\mathbb{R}$ such that $h(y_{k})<t_{k}$,
$k=1,2$. There exist $x_{1},x_{2}\in X$ such that $\Phi(x_{k},y_{k})<t_{k}$,
$k=1,2$ from which
\[
\begin{aligned}h(\lambda y_{1}+(1-\lambda)y_{2}) & \le\Phi(\lambda x_{1}+(1-\lambda)x_{2},\lambda y_{1}+(1-\lambda)y_{2})\\
 & \le\lambda\Phi(x_{1},y_{1})+(1-\lambda)\Phi(x_{2},y_{2})\le\lambda t_{1}+(1-\lambda)t_{2}.
\end{aligned}
\]
Let $t_{k}\downarrow h(y_{k})$, $k=1,2$ to get (\ref{eq:-139}).

If, for some $y\in Y$, $h(y)=-\infty$ then, for every $y^{*}\in Y^{*}$,
$h^{*}(y^{*})=\Phi^{*}(0,y^{*})=+\infty$. Let $t>0$ be such that
$-ty\in V$ and let $\lambda=(1+t)^{-1}\in(0,1)$. From $h(0)\le\lambda h(-ty)+(1-\lambda)h(y)$
we get that $h(0)=-\infty$.

We proved that $h$ is improper (that is, $h(y)=-\infty$, for some
$y\in Y$) iff $h(0)=-\infty$ in which case (\ref{eq:-138}) holds.

It remains that $h(0)\in\mathbb{R}$, i.e., $h\in\Lambda(Y)$. According
to Proposition \ref{cfc}, $h$ is $\tau_{Y}-$continuous at $0\in\operatorname*{int}\operatorname*{dom}h\subset D(\partial h)$.

Let $\bar{y}^{*}\in\partial h(0)$, that is, $h(0)+h^{*}(\bar{y}^{*})=0\le h(0)+h^{*}(y^{*})$,
for every $y^{*}\in Y^{*}$. Hence, for every $y^{*}\in Y^{*}$, $h^{*}(\bar{y}^{*})\le h^{*}(y^{*})$
followed by
\[
\inf_{x\in X}\Phi(x,0)=h(0)=-h^{*}(\bar{y}^{*})=-\Phi^{*}(0,\bar{y}^{*})=\max_{y^{*}\in Y^{*}}(-\Phi^{*}(0,y^{*})).
\]

Alternatively, one can use (\ref{eq:-25}).
\end{proof}
\begin{thm}
Let $(X,\tau_{X})$ be a topological vector space and let $f,g:X\to\overline{\mathbb{R}}$
be proper convex. Assume that there exists $x_{0}\in\operatorname{dom}f\cap\operatorname{dom}g$
such that $g$ is $\tau_{X}-$continuous at $x_{0}$. Then for every
$x\in\operatorname*{dom}f\cap\operatorname*{dom}g$, $y\in X^{*}$,
\begin{equation}
\partial(f+g)(x)=\partial f(x)+\partial g(x),\label{eq:-58}
\end{equation}
\begin{equation}
(f+g)^{*}(y)=\min\{f^{*}(v)+g^{*}(y-v)\mid v\in X^{*}\}.\label{eq:-59}
\end{equation}

Here ``$\min$'' stands for an infimum which is attained when finite.
\end{thm}

\begin{proof}
For a fixed $y\in X^{*}$ define $\Phi_{y}(x,u)\coloneqq f(x)+g(x+u)-\langle x,y\rangle$,
$(x,u)\in X\times X$.

Since $x_{0}\in\operatorname{dom}f\cap\operatorname{dom}g$ and $g$
is $\tau_{X}-$continuous at $x_{0}$, then $(x_{0},0)\in\operatorname{dom}\Phi_{y}$
and $u\mapsto\Phi_{y}(x_{0},u)=f(x_{0})+g(x_{0}+u)-\langle x_{0},y\rangle$
is $\tau_{X}-$continuous at $0$.

For $v\in X^{*}$,
\[
\begin{aligned}\Phi_{y}^{*}(0,v) & =\sup_{x,u\in X}\{\langle u,v\rangle-f(x)-g(x+u)+\langle x,y\rangle\}\\
 & =\sup_{x,w\in X}\{\langle w-x,v\rangle-f(x)-g(w)+\langle x,y\rangle\}\\
 & =g^{*}(v)+f^{*}(y-v).
\end{aligned}
\]
Apply Theorem \ref{FDFC} for $(Y,\tau_{Y})=(X,\tau_{X})$ and $\Phi$
to get
\[
\inf_{x\in X}\Phi_{y}(x,0)=\max_{v\in X^{*}}\big(-\Phi_{y}^{*}(0,v)\big),
\]
which translates into (\ref{eq:-59}). Theorem \ref{f+g} completes
the argument.
\end{proof}

\end{document}